\documentclass[preprint,12pt]{elsarticle}

\usepackage{amsmath,amssymb,amsthm,mathrsfs}
\usepackage{booktabs}
\usepackage{array}
\usepackage{enumitem}
\allowdisplaybreaks
\usepackage{graphicx}
\usepackage[colorlinks=true,linkcolor=blue,citecolor=blue,urlcolor=blue]{hyperref}
\IfFileExists{orcidlink.sty}{\usepackage{orcidlink}}{}
\providecommand{\orcidlink}[1]{\href{https://orcid.org/#1}{\textsuperscript{\textsc{iD}}}}
\theoremstyle{plain}
\newtheorem{theorem}{Theorem}[section]
\newtheorem{proposition}[theorem]{Proposition}
\newtheorem{lemma}[theorem]{Lemma}
\newtheorem{corollary}[theorem]{Corollary}
\theoremstyle{definition}
\newtheorem{definition}[theorem]{Definition}
\newtheorem{remark}[theorem]{Remark}
\numberwithin{equation}{section}

\newcommand{\D}{\mathbb{D}}
\newcommand{\Rm}{\mathcal{R}_m}
\newcommand{\PP}{\mathcal{P}}
\newcommand{\sn}{\operatorname{sn}}
\newcommand{\cn}{\operatorname{cn}}
\newcommand{\dn}{\operatorname{dn}}
\newcommand{\sech}{\operatorname{sech}}
\newcommand{\Ree}{\operatorname{Re}}
\DeclareMathOperator{\Hd}{H}

\makeatletter
\def\ps@pprintTitle{\let\@oddhead\@empty\let\@evenhead\@empty
  \let\@oddfoot\@empty\let\@evenfoot\@empty}
\makeatother

\begin{document}

\begin{frontmatter}

\title{Sharp Third Hankel Determinant and Three-Fold Symmetric Extremals
for a Spherical-Pendulum-Generated Carath\'eodory Class}

\author[bag]{Zainab H. Mahmood\orcidlink{0000-0001-5071-4173}\corref{cor1}}
\ead{zainab.mahmood@sc.uobaghdad.edu.iq}

\author[kar]{Bassim K. Mihsin\orcidlink{0009-0006-7225-2436}}
\ead{bassim_kareem@karbala.edu.iq}

\author[tik]{Reem O. Rasheed\orcidlink{0000-0001-8003-8305}}
\ead{reemamran@tu.edu.iq}

\author[qad]{Waggas Galib Atshan\orcidlink{0000-0002-7033-8993}}
\ead{waggas.galib@qu.edu.iq}

\cortext[cor1]{Corresponding author.}

\affiliation[bag]{organization={Department of Mathematics, College of Science,
University of Baghdad}, city={Baghdad}, country={Iraq}}
\affiliation[kar]{organization={General Directorate of Education in Karbala},
city={Karbala}, country={Iraq}}
\affiliation[tik]{organization={Department of Mathematics, College of Education
Tuzkhurmatu, Tikrit University}, city={Tikrit}, country={Iraq}}
\affiliation[qad]{organization={Department of Mathematics, College of Science,
University of Al-Qadisiyah}, city={Diwaniyah}, country={Iraq}}

\begin{abstract}
The normalized radial nutation of a spherical pendulum is governed, after an
affine change of the polar variable and a rescaling of time, by
$(du/ds)^2=4u(1-u)(1-mu)$, so that $u=\sn^2(s\mid m)$. Taking the associated
$\cn^2$-profile as a normalized periodic density on the circle and applying the
Herglotz transform produces a Carath\'eodory function $\Psi_m$ whose Taylor
coefficients admit the closed elliptic-nome form
$L_n(m)=\Lambda(m)\,nQ(m)^n/(1-Q(m)^{2n})$, where $Q$ is the nome and
$\Lambda(m)=2\pi^2/\{K(m)[E(m)-(1-m)K(m)]\}$. We establish a normalization
identity equivalent to $\Lambda^{-1}=\tfrac14\sum_{j\ge0}\sech^2((j+\tfrac12)A)$
with $Q=e^{-A}$, and deduce from it the strict inequality
$\Lambda>4(1-Q^2)/(1+Q^2)$ together with a coefficient hierarchy and strict
log-concavity relations. For the derivative-subordination class
$\Rm=\{f: f'=\Psi_m\circ\omega,\ \omega\ \text{a Schwarz function}\}$ we prove
the sharp estimate $|\Hd_3(1)|\le L_1(m)^2/16$ for every $m\in(0,1)$. The proof
combines the Schur parametrization, an exact grouping of the twelve phase
monomials of $\Hd_3(1)/L_1^2$, reductions in the fourth and third Schur radii, a
convex-envelope reduction in $L_1$ performed on the normalized determinant, a
local coercivity estimate near the extremal point, and exact rational Bernstein
positivity certificates. Equality holds for
$f_\theta(z)=\int_0^z\Psi_m(e^{i\theta}t^3)\,dt$, a family that is three-fold
rotationally symmetric. A compatibility residual shows that this pure-cubic
equality configuration does not transfer simultaneously to the inverse side.
\end{abstract}


\end{frontmatter}

\section{Introduction}\label{sec:intro}

For $f(z)=z+\sum_{n\ge2}a_nz^n$ analytic in $\D=\{z:|z|<1\}$, the third Hankel
determinant is
\begin{equation}\label{eq:H3def}
\Hd_3(1)=\det
\begin{pmatrix}
1&a_2&a_3\\ a_2&a_3&a_4\\ a_3&a_4&a_5
\end{pmatrix}
=a_3(a_2a_4-a_3^2)-a_4(a_4-a_2a_3)+a_5(a_3-a_2^2).
\end{equation}
Hankel determinants of univalent functions were introduced into the coefficient
theory by Pommerenke \cite{Pom1966,Pom1967}; sharp bounds for $|\Hd_3(1)|$
resisted for a long time and were obtained only recently for the classical
families: $4/135$ for convex functions \cite{KLS2018}, $4/9$ for starlike
functions \cite{KLT2022}, and
\begin{equation}\label{eq:BTsharp}
|\Hd_3(1)|\le \tfrac14
\end{equation}
for the class $\mathcal R$ of functions of bounded turning, $\Ree f'>0$
\cite{KL2021}; sharp third-order estimates have since been carried to
neighbouring families, for instance to the inverse $k$-th root transformation
of classes of bounded boundary rotation \cite{MRMA2026}. In \eqref{eq:BTsharp} equality is attained by a function whose
derivative is a pure cubic composition, a phenomenon that recurs throughout the
subject.

The difficulty of such bounds is structural rather than technical:
$\Hd_3(1)$ couples $a_2,\dots,a_5$ nonlinearly, so coefficientwise estimates
$|a_n|\le c_n$ lose the sharp constant, and the joint feasible geometry of the
initial coefficients must be controlled. In the present problem even the phase
structure is delicate: majorizing the expanded determinant term by term already
exceeds the sharp constant, and only a grouping of the twelve phase monomials
before moduli are taken recovers it (Section~\ref{sec:schur}).

A large part of the recent literature replaces $\Ree f'>0$ by a subordination
$f'\prec\psi$, where $\psi$ is an explicitly prescribed analytic function with
positive real part --- a Janowski quotient \cite{Jan1970}, a Ma--Minda function
\cite{MaMinda1994}, or a function chosen from a catalogue of elementary
expressions. The subordinating function is, in these treatments, an input:
it is selected, not derived, and each choice is then analyzed separately.

The present paper proceeds differently. We do not prescribe the generator; we
\emph{derive} it. The starting point is the classical spherical pendulum. Its
polar motion, written in $x=\cos\theta$, obeys
$(x')^2=2(h+x)(1-x^2)-\mu^2$, a cubic-energy equation whose bounded solutions
oscillate between two turning points. After an affine normalization of $x$
carrying the turning points to $\{0,1\}$, and a rescaling of time, the radial
nutation satisfies
\[
\Bigl(\frac{du}{ds}\Bigr)^{2}=4u(1-u)(1-mu),\qquad u(s)=\sn^{2}(s\mid m),
\]
with an elliptic modulus $m$ determined by the turning points. The
corresponding $\cn^{2}$-profile, normalized to unit mean, is a nonnegative
$2\pi$-periodic density $\rho_m$; its Herglotz transform $\Psi_m$ is a
Carath\'eodory function, and this is the generator of the paper. Its Taylor
coefficients are not arbitrary: the classical Fourier expansion of $\dn^2$
yields the closed form
\begin{equation}\label{eq:Lnintro}
L_n(m)=\Lambda(m)\,\frac{nQ(m)^{n}}{1-Q(m)^{2n}},
\end{equation}
$Q$ being the elliptic nome. Thus the mechanical model equips the coefficient
sequence with an exact elliptic law, and the analysis of the associated
derivative-subordination class
\[
\Rm=\bigl\{f:\ f'=\Psi_m\circ\omega,\ \omega\ \text{a Schwarz function}\bigr\}
\]
becomes an analysis of a one-parameter family of Carath\'eodory generators
rather than of a single prescribed one.

Our principal result is the sharp bound
\begin{equation}\label{eq:mainintro}
|\Hd_3(1;f)|\le\frac{L_1(m)^2}{16},\qquad f\in\Rm,\quad 0<m<1,
\end{equation}
established uniformly in $m$. Sharpness is realized by
$f_\theta(z)=\int_0^z\Psi_m(e^{i\theta}t^3)\,dt$; the pure-cubic Schwarz
function forces a lacunary expansion supported on exponents $\equiv1\pmod 3$,
so that the extremal family is invariant under $z\mapsto e^{2\pi i/3}z$ in the
sense $f_\theta(\zeta z)=\zeta f_\theta(z)$. Three-fold rotational symmetry is
therefore not imposed on the class: it is produced by the extremal
configuration of the Hankel problem.

The algebraic shape $B_1^2/16$ of the constant in \eqref{eq:mainintro} is not
new; it is the expected form for derivative-subordination classes, and
\eqref{eq:mainintro} is consistent with \eqref{eq:BTsharp}: as $m\to1^-$ one has
$Q(m)\to1$, $L_n(m)\to2$, $\Psi_m\to(1+z)/(1-z)$ locally uniformly, and
$L_1(m)^2/16\to1/4$ (Proposition~\ref{prop:limit}). The contribution of this
paper lies elsewhere, namely in the following combination.

\begin{enumerate}[label=(\roman*),leftmargin=2.2em]
\item A Herglotz--Carath\'eodory generator is derived from the normalized
nutation profile of the spherical pendulum
(Sections~\ref{sec:mech}--\ref{sec:gen}).
\item Its Taylor coefficients satisfy the exact elliptic-nome law
\eqref{eq:Lnintro} (Theorem~\ref{thm:Ln}), together with the normalization
identity $\sum_{n\ge1}(-1)^{n-1}L_n=1$ (Proposition~\ref{prop:normid}).
\item That identity yields the load-bearing inequality
$\Lambda>4(1-Q^2)/(1+Q^2)$ (Lemma~\ref{lem:load}), on which the coefficient
hierarchy, the envelope of admissible $L_1$, and the obstruction of
Section~\ref{sec:biuniv} all rest; strict log-concavity relations are obtained
in closed factored form (Proposition~\ref{prop:logconc}).
\item The sharp bound \eqref{eq:mainintro} is proved uniformly over the
continuous family $0<m<1$ (Theorem~\ref{thm:main}), not for a single generator.
\item The global reduction is performed on the \emph{normalized} determinant
$\Hd_3(1)/L_1^2$, which is affine in $L_1$ and thereby converts the problem into
a concave minimization reducible to three envelope branches
(Proposition~\ref{prop:convex}).
\item The finitely many remaining polynomial positivity problems are settled by
exact rational Bernstein certificates, independently reproducible from the
supplementary script.
\item Equality is attained by an explicit three-fold symmetric family
(Section~\ref{sec:sym}).
\item The family interpolates between two classical generators,
$\Psi_m\to1+z$ as $m\to0^{+}$ and $\Psi_m\to(1+z)/(1-z)$ as $m\to1^{-}$
(Propositions~\ref{prop:limit0} and \ref{prop:limit}).
\item The forward pure-cubic equality configuration is shown not to occur
simultaneously on the inverse side (Section~\ref{sec:biuniv}).
\end{enumerate}

Throughout, $\PP$ denotes the Carath\'eodory class of analytic $p$ with $p(0)=1$
and $\Ree p>0$ in $\D$; $K(m)$ and $E(m)$ are the complete elliptic integrals of
the first and second kind with parameter $m$; $\sn,\cn,\dn$ are the Jacobi
elliptic functions.

\section{Spherical-pendulum nutation and elliptic normalization}\label{sec:mech}

Let a point mass move on a sphere under uniform gravity. With $\theta$ the polar
angle measured from the downward vertical, $\varphi$ the azimuth, and units
normalized so that the length and the gravitational parameter are unity, the
azimuthal momentum $\mu=\sin^2\theta\,\dot\varphi$ and the energy $h$ are
conserved, and $\dot\theta^2=2(h+\cos\theta)-\mu^2/\sin^2\theta$. Setting
\begin{equation}\label{eq:xdef}
x=\cos\theta,\qquad x'=-\sin\theta\,\dot\theta,
\end{equation}
one obtains the radial equation in the standard form (see, e.g.,
\cite[Ch.~VI]{Whittaker1937})
\begin{equation}\label{eq:radial}
(x')^{2}=2(h+x)(1-x^{2})-\mu^{2}=:F(x).
\end{equation}

We work with the following turning-point data.

\begin{lemma}\label{lem:turning}
Let
\begin{equation}\label{eq:domain}
-1<a<b<1,\qquad a+b>0,
\end{equation}
and define
\begin{equation}\label{eq:chmu}
c=-\frac{1+ab}{a+b},\qquad
h=\frac{1-a^{2}-ab-b^{2}}{a+b},\qquad
\mu^{2}=\frac{2(1-a^{2})(1-b^{2})}{a+b}.
\end{equation}
Then $F(x)=-2(x-a)(x-b)(x-c)$, and
\[
c<-1<a<b<1,\qquad \mu^{2}>0,\qquad b-c=\frac{1+2ab+b^{2}}{a+b}>0 .
\]
\end{lemma}

\begin{proof}
Expanding $-2(x-a)(x-b)(x-c)$ and comparing with
$F(x)=-2x^3-2hx^2+2x+2h-\mu^2$ gives
\[
a+b+c=-h,\qquad ab+bc+ca=-1,\qquad 2abc=2h-\mu^{2}.
\]
First, $b>0$: if $b\le0$ then $a<b\le0$ and $a+b<0$, contradicting
\eqref{eq:domain}. The second relation gives $c=-(1+ab)/(a+b)$; substituting
into the first gives
\[
h=-(a+b)+\frac{1+ab}{a+b}=\frac{1-a^{2}-ab-b^{2}}{a+b},
\]
and the third gives
\[
\mu^{2}=2h-2abc=\frac{2\bigl[(1-a^{2}-ab-b^{2})+ab(1+ab)\bigr]}{a+b}
=\frac{2(1-a^{2})(1-b^{2})}{a+b}.
\]
Since $|a|,|b|<1$ and $a+b>0$, $\mu^2>0$. Next,
\[
(1+ab)-(a+b)=(1-a)(1-b)>0
\]
gives $(1+ab)/(a+b)>1$, i.e. $c<-1$; and
\[
(1+2ab+b^{2})-(1-b^{2})=2b(a+b)>0
\]
gives $1+2ab+b^{2}>1-b^{2}>0$, since $b>0$ and $a+b>0$; whence $b-c>0$.
\end{proof}

Thus the physical motion takes place on $a\le x\le b$, where $F\ge0$, and
$x$ oscillates between the two turning points --- the nutation. Condition
\eqref{eq:domain} permits $a<0$, that is, orbits crossing the equator, and
Proposition~\ref{prop:mrange} shows that this is essential.

\begin{proposition}[Elliptic normalization]\label{prop:normalization}
Under the hypotheses of Lemma~\ref{lem:turning} put
\begin{equation}\label{eq:mdef}
m=\frac{b-a}{b-c}=\frac{b^{2}-a^{2}}{1+2ab+b^{2}} .
\end{equation}
Then $0<m<1$, and under the affine substitution and time rescaling
\begin{equation}\label{eq:affine}
x=b-(b-a)u,\qquad s=t\sqrt{\tfrac{b-c}{2}},
\end{equation}
the radial equation \eqref{eq:radial} becomes
\begin{equation}\label{eq:ellred}
\Bigl(\frac{du}{ds}\Bigr)^{2}=4u(1-u)(1-mu),
\end{equation}
whose solution with $u(0)=0$ is
\begin{equation}\label{eq:sn2}
u(s)=\sn^{2}(s\mid m).
\end{equation}
\end{proposition}

\begin{proof}
Positivity of $m$ is clear from $b>a$ and $b-c>0$; and
\[
1-m=\frac{(1+2ab+b^{2})-(b^{2}-a^{2})}{1+2ab+b^{2}}
=\frac{1+2ab+a^{2}}{1+2ab+b^{2}}
=\frac{(a+b)^{2}+(1-b^{2})}{1+2ab+b^{2}}>0 ,
\]
so $m<1$. Under \eqref{eq:affine},
\[
x-a=(b-a)(1-u),\quad x-b=-(b-a)u,\quad
x-c=(b-c)\Bigl(1-\frac{b-a}{b-c}\,u\Bigr)=(b-c)(1-mu),
\]
and $x'=-(b-a)\,du/dt$. Hence, by Lemma~\ref{lem:turning},
\[
\begin{aligned}
(b-a)^{2}\Bigl(\frac{du}{dt}\Bigr)^{2}
&=-2(b-a)(1-u)\cdot\bigl(-(b-a)u\bigr)\cdot(b-c)(1-mu)\\
&=2(b-a)^{2}(b-c)\,u(1-u)(1-mu),
\end{aligned}
\]
which is \eqref{eq:ellred} after the stated rescaling of $t$. Finally,
$\frac{d}{ds}\sn^{2}=2\sn\cn\dn$ and $\cn^2=1-\sn^2$, $\dn^2=1-m\sn^2$ give
\[
\Bigl(\frac{d}{ds}\sn^{2}\Bigr)^{2}=4\sn^{2}(1-\sn^{2})(1-m\sn^{2}),
\]
so \eqref{eq:sn2} solves \eqref{eq:ellred}.
\end{proof}

\begin{proposition}[Range of the modulus]\label{prop:mrange}
Let $\Omega=\{(a,b):-1<a<b<1,\ a+b>0\}$ and let $m:\Omega\to\mathbb R$ be given
by \eqref{eq:mdef}. Then $m(\Omega)=(0,1)$.
\end{proposition}

\begin{proof}
$\Omega$ is an intersection of open half-planes, hence convex and connected, and
$m$ is continuous on $\Omega$ (the denominator is positive there by
Lemma~\ref{lem:turning}); therefore $m(\Omega)$ is an interval contained in
$(0,1)$ by Proposition~\ref{prop:normalization}. Letting $a\to b^-$ with $b$
fixed gives $m\to0$, so $\inf m(\Omega)=0$. For the supremum take
\[
a=-1+\delta,\qquad b=1-\tfrac{\delta^{2}}{2},\qquad 0<\delta<1,
\]
which lies in $\Omega$ because $a+b=\delta-\delta^{2}/2>0$. Then
\[
b^{2}-a^{2}=2\delta-2\delta^{2}+\tfrac{\delta^{4}}{4},\qquad
1+2ab+b^{2}=2\delta-\delta^{3}+\tfrac{\delta^{4}}{4},
\]
so that
\[
m=\frac{\delta^{2}+2\delta-4}{\delta^{2}-2\delta-4}\longrightarrow1
\qquad(\delta\to0^{+}).
\]
Hence $\sup m(\Omega)=1$, and since $0<m<1$ strictly, $m(\Omega)=(0,1)$.
\end{proof}

\begin{remark}\label{rem:interpretation}
Two comments on the scope of $m$.

(i) The restricted domain $0<a<b<1$, in which the motion stays in the upper
hemisphere, does \emph{not} realize the full range: there
\[
\tfrac12-m=\frac{1+2a^{2}+2ab-b^{2}}{2(1+2ab+b^{2})}>0,
\]
so $m<1/2$. The corrected domain \eqref{eq:domain} is used throughout.

(ii) The modulus $m$ parametrizes the \emph{normalized radial nutation profile}
\eqref{eq:sn2}, not the complete physical orbit: distinct pairs $(a,b)$, and
therefore distinct energies $h$ and azimuthal momenta $\mu$, can produce the same
$m$. No claim is made that $m$ determines the spherical-pendulum motion.
\end{remark}

\section{The nutation-induced Herglotz--Carath\'eodory generator}\label{sec:gen}

By Proposition~\ref{prop:normalization} the normalized nutation profile is
$\sn^{2}(s\mid m)$, with complementary profile
$\cn^{2}=1-\sn^{2}$, of period $2K(m)$. We transplant one period of $\cn^{2}$ to
the circle and normalize.

\begin{lemma}\label{lem:density}
For $0<m<1$ set
\begin{equation}\label{eq:C0}
C_{0}(m)=\frac{E(m)-(1-m)K(m)}{mK(m)}
\end{equation}
and
\begin{equation}\label{eq:rho}
\rho_m(\vartheta)=\frac{1}{C_{0}(m)}\,
\cn^{2}\!\Bigl(\frac{K(m)\vartheta}{\pi}\,\Big|\,m\Bigr),
\qquad \vartheta\in[0,2\pi] .
\end{equation}
Then $\rho_m\ge0$, $\rho_m$ is even, $2\pi$-periodic, real-analytic, and
\[
\frac{1}{2\pi}\int_{0}^{2\pi}\rho_m(\vartheta)\,d\vartheta=1 .
\]
Finally $\rho_m(\pi)=0$.
\end{lemma}

\begin{proof}
The map $\vartheta\mapsto v=K\vartheta/\pi$ carries $[0,2\pi]$ onto $[0,2K]$,
which is exactly one period of $\cn^{2}$; evenness and periodicity follow from
those of $\cn^2$. From $\cn^{2}=(\dn^{2}-(1-m))/m$ and
$\int_{0}^{K}\dn^{2}=E(m)$,
\[
\frac{1}{2K}\int_{0}^{2K}\cn^{2}(v\mid m)\,dv
=\frac1K\int_{0}^{K}\frac{\dn^{2}-(1-m)}{m}\,dv
=\frac{E(m)-(1-m)K(m)}{mK(m)}=C_{0}(m),
\]
which gives the normalization. Finally $\cn(K\mid m)=0$, so $\rho_m(\pi)=0$.
\end{proof}

\begin{figure}[t]
\centering
\includegraphics{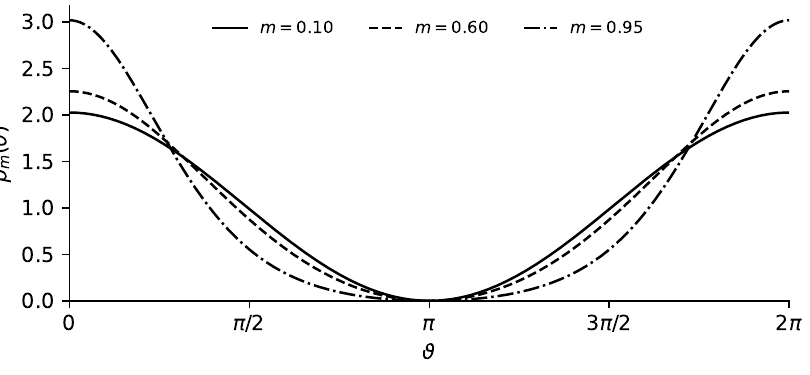}
\caption{The normalized nutation density $\rho_m$ of \eqref{eq:rho} for three
values of the modulus, illustrating Lemma~\ref{lem:density}: $\rho_m\ge0$, unit
mean, and the double zero at $\vartheta=\pi$ that yields the normalization
identity \eqref{eq:normid}. Illustration only; no argument depends on it.}
\label{fig:rho}
\end{figure}

\begin{definition}\label{def:Psi}
For $0<m<1$ the \emph{nutation-induced generator} is the Herglotz transform
\begin{equation}\label{eq:Psi}
\Psi_m(z)=\frac{1}{2\pi}\int_{0}^{2\pi}
\frac{e^{i\vartheta}+z}{e^{i\vartheta}-z}\,\rho_m(\vartheta)\,d\vartheta,
\qquad z\in\D,
\end{equation}
and we write
\begin{equation}\label{eq:Lseries}
\Psi_m(z)=1+\sum_{n\ge1}L_n(m)z^{n}.
\end{equation}
\end{definition}

Since $\rho_m\ge0$ has unit mean, $\Psi_m\in\PP$; the coefficients are real
because $\rho_m$ is even, and $|L_n|\le2$ by the Carath\'eodory coefficient
bound \cite{Car1911}.

\begin{theorem}[Coefficient law]\label{thm:Ln}
Let
\begin{equation}\label{eq:QLambda}
Q(m)=\exp\Bigl(-\frac{\pi K(1-m)}{K(m)}\Bigr),\qquad
\Lambda(m)=\frac{2\pi^{2}}{K(m)\bigl[E(m)-(1-m)K(m)\bigr]} .
\end{equation}
Then $0<Q(m)<1$ and
\begin{equation}\label{eq:Ln}
\boxed{\ L_n(m)=\Lambda(m)\,\frac{nQ(m)^{n}}{1-Q(m)^{2n}}\ },\qquad n\ge1 .
\end{equation}
\end{theorem}

\begin{proof}
Expanding the Herglotz kernel,
$\frac{e^{i\vartheta}+z}{e^{i\vartheta}-z}=1+2\sum_{n\ge1}e^{-in\vartheta}z^{n}$,
and using that $\rho_m$ is real and even,
\begin{equation}\label{eq:Lfourier}
L_n=\frac1\pi\int_{0}^{2\pi}\rho_m(\vartheta)\cos(n\vartheta)\,d\vartheta .
\end{equation}
The classical Fourier expansion of the square of the delta amplitude
(\cite[\S22.6]{WW1927}, \cite[\S911.01]{ByrdFriedman1971}) reads, with nome
$Q=Q(m)$,
\begin{equation}\label{eq:dn2}
\dn^{2}(v\mid m)=\frac{E(m)}{K(m)}
+\frac{2\pi^{2}}{K(m)^{2}}\sum_{n\ge1}\frac{nQ^{n}}{1-Q^{2n}}
\cos\frac{n\pi v}{K(m)} .
\end{equation}
Since $\cn^{2}=(\dn^{2}-(1-m))/m$ and $v=K\vartheta/\pi$ turns
$\cos(n\pi v/K)$ into $\cos(n\vartheta)$, the $n$-th cosine coefficient of
$\rho_m$ equals
\[
\frac{1}{C_{0}(m)}\cdot\frac1m\cdot\frac{2\pi^{2}}{K(m)^{2}}\,
\frac{nQ^{n}}{1-Q^{2n}}
=\frac{mK(m)}{E(m)-(1-m)K(m)}\cdot\frac{1}{m}\cdot\frac{2\pi^{2}}{K(m)^{2}}\,
\frac{nQ^{n}}{1-Q^{2n}},
\]
which is $\Lambda(m)\,nQ^{n}/(1-Q^{2n})$. Since
$\frac1\pi\int_{0}^{2\pi}\cos^{2}(n\vartheta)\,d\vartheta=1$, formula
\eqref{eq:Lfourier} identifies this cosine coefficient with $L_n$.
\end{proof}

\begin{remark}\label{rem:closedform}
Summing \eqref{eq:Ln} as a Lambert-type series gives the closed form
\[
\Psi_m(z)=1+\Lambda(m)\sum_{k\ge0}\frac{Q^{2k+1}z}{(1-Q^{2k+1}z)^{2}},
\qquad z\in\D,
\]
i.e. $\Psi_m-1$ is a $\Lambda$-multiple of a superposition of Koebe kernels
evaluated at the geometrically contracted points $Q^{2k+1}z$. We shall not use
this representation, but it explains the arithmetic structure of \eqref{eq:Ln}.
\end{remark}

The following identity is a direct consequence of the vanishing of the density
at $\vartheta=\pi$ and is used repeatedly.

\begin{proposition}[Normalization identity]\label{prop:normid}
With $q=Q(m)$ and $q=e^{-A}$, $A>0$,
\begin{equation}\label{eq:normid}
\sum_{n\ge1}(-1)^{n-1}L_n(m)=1
\quad\Longleftrightarrow\quad
\frac{1}{\Lambda(m)}=\sum_{k\ge0}\frac{q^{2k+1}}{(1+q^{2k+1})^{2}}
=\frac14\sum_{j\ge0}\sech^{2}\Bigl(\bigl(j+\tfrac12\bigr)A\Bigr).
\end{equation}
\end{proposition}

\begin{proof}
By \eqref{eq:Ln}, $L_n=O(nq^{n})$, so the Fourier series of $\rho_m$ converges
absolutely and uniformly; evaluating it at $\vartheta=\pi$ and using
$\rho_m(\pi)=0$ (Lemma~\ref{lem:density}) gives
$0=1+\sum_{n\ge1}(-1)^{n}L_n$, i.e. the left identity. Substituting
\eqref{eq:Ln} and expanding the geometric series,
\[
\begin{aligned}
\sum_{n\ge1}(-1)^{n-1}\frac{nq^{n}}{1-q^{2n}}
&=\sum_{n\ge1}(-1)^{n-1}n\sum_{k\ge0}q^{n(2k+1)}\\
&=\sum_{k\ge0}\sum_{n\ge1}(-1)^{n-1}n\,\bigl(q^{2k+1}\bigr)^{n}
=\sum_{k\ge0}\frac{q^{2k+1}}{(1+q^{2k+1})^{2}},
\end{aligned}
\]
all rearrangements being justified by absolute convergence. Finally
$q^{j}/(1+q^{j})^{2}=\bigl(q^{-j/2}+q^{j/2}\bigr)^{-2}
=\tfrac14\sech^{2}(jA/2)$, and $j=2k+1$ gives the stated form.
\end{proof}

\section{Coefficient geometry of $\Psi_m$}\label{sec:coeff}

Throughout this section we abbreviate
\begin{equation}\label{eq:qell}
q=Q(m)\in(0,1),\qquad \ell=L_1(m),\qquad q=e^{-A},\ A>0 .
\end{equation}

\subsection{The load-bearing inequality}

\begin{lemma}\label{lem:load}
For all $0<m<1$,
\begin{equation}\label{eq:load}
\Lambda(m)>4\tanh A=\frac{4(1-q^{2})}{1+q^{2}},
\qquad\text{equivalently}\qquad
\ell>\frac{4q}{1+q^{2}} .
\end{equation}
\end{lemma}

\begin{proof}
For every $j\ge0$ we claim
\begin{equation}\label{eq:termwise}
\sech^{2}\Bigl(\bigl(j+\tfrac12\bigr)A\Bigr)
<\frac{\tanh\bigl((j+1)A\bigr)-\tanh(jA)}{\tanh A} .
\end{equation}
Indeed, $\tanh P-\tanh Q=\sinh(P-Q)/(\cosh P\cosh Q)$ with $P-Q=A$ turns the
right-hand side of \eqref{eq:termwise} into
$\cosh A/\bigl[\cosh((j+1)A)\cosh(jA)\bigr]$, so that \eqref{eq:termwise} is
equivalent to
\[
\cosh^{2}\Bigl(\bigl(j+\tfrac12\bigr)A\Bigr)\cosh A-\cosh\bigl((j+1)A\bigr)\cosh(jA)>0 .
\]
By the product and double-angle formulas,
\[
\cosh^{2}\Bigl(\bigl(j+\tfrac12\bigr)A\Bigr)=\tfrac12\bigl[\cosh((2j+1)A)+1\bigr],
\]
\[
\cosh\bigl((j+1)A\bigr)\cosh(jA)=\tfrac12\bigl[\cosh((2j+1)A)+\cosh A\bigr],
\]
whence
\begin{equation}\label{eq:coshid}
\cosh^{2}\Bigl(\bigl(j+\tfrac12\bigr)A\Bigr)\cosh A-\cosh\bigl((j+1)A\bigr)\cosh(jA)
=\tfrac12\cosh\bigl((2j+1)A\bigr)\bigl(\cosh A-1\bigr)>0
\end{equation}
for $A>0$. Summing \eqref{eq:termwise} over $j\ge0$ and telescoping the right
side, with $\tanh(jA)\to1$, gives
$\sum_{j\ge0}\sech^{2}((j+\tfrac12)A)<\coth A$. By
Proposition~\ref{prop:normid}, $\Lambda^{-1}<\tfrac14\coth A$, i.e.
$\Lambda>4\tanh A$. Since $q=e^{-A}$ we have
$\tanh A=(1-q^{2})/(1+q^{2})$, and $\ell=\Lambda q/(1-q^{2})$ converts this into
$\ell>4q/(1+q^{2})$.
\end{proof}

Retaining instead only the term $k=0$ in \eqref{eq:normid} gives the companion
bound.

\begin{corollary}[Envelope of admissible $\ell$]\label{cor:envelope}
For all $0<m<1$,
\begin{equation}\label{eq:envelope}
\frac{4q}{1+q^{2}}<\ell\le\min\Bigl\{\frac{1+q}{1-q},\,2\Bigr\},
\end{equation}
and the two upper bounds cross exactly at $q=\tfrac13$, where
$(1+q)/(1-q)=2$.
\end{corollary}

\begin{proof}
All terms in \eqref{eq:normid} are positive, so
$\Lambda^{-1}>q/(1+q)^{2}$, i.e. $\Lambda<(1+q)^{2}/q$; since
$\ell=\Lambda q/(1-q^{2})$ this reads $\ell<(1+q)/(1-q)$. The bound $\ell\le2$
is the Carath\'eodory inequality. Finally $(1+q)/(1-q)=2\iff q=1/3$.
\end{proof}

\subsection{Exact $q$-coupling and the coefficient hierarchy}

\begin{proposition}[$q$-coupling]\label{prop:coupling}
With $q,\ell$ as in \eqref{eq:qell},
\begin{equation}\label{eq:coupling}
L_2=\ell\,\frac{2q}{1+q^{2}},\qquad
L_3=\ell\,\frac{3q^{2}}{1+q^{2}+q^{4}},\qquad
L_4=\ell\,\frac{4q^{3}}{(1+q^{2})(1+q^{4})} .
\end{equation}
More generally $L_n=\ell\,r_n(q)$ with
$r_n(q)=nq^{n-1}(1-q^{2})/(1-q^{2n})$.
\end{proposition}

\begin{proof}
By \eqref{eq:Ln}, $L_n/L_1=nq^{n-1}(1-q^{2})/(1-q^{2n})$; the three displayed
cases follow from $1-q^{4}=(1-q^{2})(1+q^{2})$,
$1-q^{6}=(1-q^{2})(1+q^{2}+q^{4})$ and
$1-q^{8}=(1-q^{2})(1+q^{2})(1+q^{4})$.
\end{proof}

\begin{proposition}[Hierarchy]\label{prop:hierarchy}
For all $0<m<1$,
\begin{equation}\label{eq:hierarchy}
L_2<\frac{L_1^{2}}{2},\qquad L_3<\frac{L_1^{3}}{4},\qquad L_4<\frac{L_1^{4}}{8}.
\end{equation}
\end{proposition}

\begin{proof}
By \eqref{eq:coupling}, $L_2<\ell^{2}/2$ is equivalent to
$\ell>4q/(1+q^{2})$, which is Lemma~\ref{lem:load}. Using this together with
$L_3=3\ell q^{2}/(1+q^{2}+q^{4})$, the inequality $L_3<\ell^{3}/4$ follows from
\[
\ell^{2}>\frac{16q^{2}}{(1+q^{2})^{2}}
\quad\text{and}\quad
\frac{16}{(1+q^{2})^{2}}-\frac{12}{1+q^{2}+q^{4}}
=\frac{4(1-q^{2})^{2}}{(1+q^{2})^{2}(1+q^{2}+q^{4})}\ge0 .
\]
Similarly $L_4<\ell^{4}/8$ follows from $\ell^{3}>64q^{3}/(1+q^{2})^{3}$ and
\[
\frac{64}{(1+q^{2})^{3}}-\frac{32}{(1+q^{2})(1+q^{4})}
=\frac{32\bigl[2(1+q^{4})-(1+q^{2})^{2}\bigr]}{(1+q^{2})^{3}(1+q^{4})}
=\frac{32(1-q^{2})^{2}}{(1+q^{2})^{3}(1+q^{4})}\ge0 . \qedhere
\]
\end{proof}

\begin{proposition}[Strict log-concavity]\label{prop:logconc}
For all $0<m<1$,
\begin{align}
L_2^{2}-L_1L_3&=\frac{\Lambda^{2}q^{4}}
{(1+q^{2})^{2}(1-q+q^{2})(1+q+q^{2})}>0, \label{eq:lc1}\\[2pt]
L_3^{2}-L_2L_4&=\frac{\Lambda^{2}q^{6}\,(1+4q^{2}+q^{4})}
{(1+q^{2})^{2}(1+q^{4})(1-q+q^{2})^{2}(1+q+q^{2})^{2}}>0. \label{eq:lc2}
\end{align}
\end{proposition}

\begin{proof}
Write $\tau=q^{2}$. From \eqref{eq:Ln},
\[
L_2^{2}-L_1L_3=\Lambda^{2}q^{4}
\Bigl[\frac{4}{(1-\tau^{2})^{2}}-\frac{3}{(1-\tau)(1-\tau^{3})}\Bigr]
=\Lambda^{2}q^{4}\,
\frac{4(1+\tau+\tau^{2})-3(1+\tau)^{2}}{(1-\tau)^{2}(1+\tau)^{2}(1+\tau+\tau^{2})},
\]
and $4(1+\tau+\tau^{2})-3(1+\tau)^{2}=(1-\tau)^{2}$, which gives \eqref{eq:lc1}
after $1+\tau+\tau^{2}=(1-q+q^{2})(1+q+q^{2})$. Likewise
\[
\begin{aligned}
L_3^{2}-L_2L_4
&=\Lambda^{2}q^{6}
\Bigl[\frac{9}{(1-\tau^{3})^{2}}-\frac{8}{(1-\tau^{2})(1-\tau^{4})}\Bigr]\\
&=\Lambda^{2}q^{6}\,
\frac{9(1-\tau^{2})(1-\tau^{4})-8(1-\tau^{3})^{2}}
{(1-\tau^{3})^{2}(1-\tau^{2})(1-\tau^{4})},
\end{aligned}
\]
and the numerator factors as
\[
\tau^{6}-9\tau^{4}+16\tau^{3}-9\tau^{2}+1=(\tau-1)^{4}(\tau^{2}+4\tau+1).
\]
Cancelling $(1-\tau)^{4}$ against
$(1-\tau^{3})^{2}(1-\tau^{2})(1-\tau^{4})
=(1-\tau)^{4}(1+\tau+\tau^{2})^{2}(1+\tau)^{2}(1+\tau^{2})$
gives \eqref{eq:lc2}.
\end{proof}

\begin{proposition}[Monotonicity]\label{prop:monotone}
$L_1>L_2>L_3>\dots>0$, and $L_1>1$.
\end{proposition}

\begin{proof}
Fix $n\ge1$. By \eqref{eq:Ln},
$L_{n+1}<L_n$ is equivalent to
$q(n+1)(1-q^{2n})<n(1-q^{2n+2})$; dividing by $1-q>0$ this becomes
\[
(n+1)\sum_{j=1}^{2n}q^{j}<n\sum_{j=0}^{2n+1}q^{j}=:nS,
\]
that is, $(n+1)\bigl(S-1-q^{2n+1}\bigr)<nS$, i.e.
$S<(n+1)(1+q^{2n+1})$. Pairing $j$ with $2n+1-j$ and using
$(1-q^{j})(1-q^{2n+1-j})>0$ for $0<j<2n+1$,
\[
q^{j}+q^{2n+1-j}<1+q^{2n+1},
\]
and summing the $n+1$ pairs gives $S<(n+1)(1+q^{2n+1})$, as required.
Consequently, by Proposition~\ref{prop:normid},
\[
L_1=1+\sum_{k\ge1}\bigl(L_{2k}-L_{2k+1}\bigr)>1 . \qedhere
\]
\end{proof}

\begin{remark}[Non-Janowski coefficient pattern]\label{rem:janowski}
The Janowski generators $(1+Az)/(1+Bz)$, $-1\le B<A\le1$, have coefficients
$c_n=(A-B)(-B)^{n-1}$ and therefore satisfy $c_2^{2}-c_1c_3=0$ identically. By
\eqref{eq:lc1}, $L_2^{2}-L_1L_3>0$ for every $m\in(0,1)$, so $\Psi_m$ does not
have the Janowski coefficient pattern. This is a statement about coefficients
only, not a classification.
\end{remark}

\begin{proposition}[Limiting generator]\label{prop:limit}
As $m\to1^{-}$: $Q(m)\to1$, $\Lambda(m)\to0$, $L_n(m)\to2$ for every $n$, and
$\Psi_m(z)\to(1+z)/(1-z)$ locally uniformly in $\D$. In particular
$L_1(m)^{2}/16\to1/4$.
\end{proposition}

\begin{proof}
As $m\to1^{-}$, $K(1-m)\to K(0)=\pi/2$ and $K(m)\to\infty$, so
$A=\pi K(1-m)/K(m)\to0^{+}$ and $q=e^{-A}\to1$. By
Proposition~\ref{prop:normid},
\[
\frac{A}{\Lambda}=\frac14\sum_{j\ge0}A\,\sech^{2}\Bigl(\bigl(j+\tfrac12\bigr)A\Bigr),
\]
Since $\sech^{2}$ is decreasing on $[0,\infty)$,
\[
\sech^{2}\bigl((j+1)A\bigr)\le
\sech^{2}\bigl((j+\tfrac12)A\bigr)\le\sech^{2}(jA)
\qquad(j\ge0),
\]
so that, after multiplication by $A$ and summation,
\[
A\sum_{j\ge1}\sech^{2}(jA)
\ \le\ A\sum_{j\ge0}\sech^{2}\bigl((j+\tfrac12)A\bigr)
\ \le\ A\sum_{j\ge0}\sech^{2}(jA).
\]
Monotonicity also gives
$A\sum_{j\ge1}\sech^{2}(jA)\le\int_{0}^{\infty}\sech^{2}=1
\le A\sum_{j\ge0}\sech^{2}(jA)$, and the two outer sums differ by
$A\sech^{2}(0)=A$. Hence
\[
\Bigl|\,A\sum_{j\ge0}\sech^{2}\bigl((j+\tfrac12)A\bigr)-1\,\Bigr|\le A
\longrightarrow0\qquad(A\to0^{+}),
\]
so $A/\Lambda\to\tfrac14$ and $\Lambda\sim4A\to0$. Since
$(1-q^{2n})/A=(1-e^{-2nA})/A\to2n$ and $q^{n}\to1$,
\[
L_n=\Lambda\,\frac{nq^{n}}{1-q^{2n}}
=\frac{\Lambda}{A}\cdot\frac{nq^{n}}{(1-q^{2n})/A}\longrightarrow
4\cdot\frac{n}{2n}=2 .
\]
The functions $\Psi_m$ are uniformly bounded on compact subsets of $\D$ by
$|\Psi_m(z)|\le(1+|z|)/(1-|z|)$, and their Taylor coefficients converge to those
of $(1+z)/(1-z)$; by Vitali's theorem the convergence is locally uniform.
\end{proof}

\begin{proposition}[Degenerate endpoint]\label{prop:limit0}
As $m\to0^{+}$: $q=Q(m)\to0$, $\Lambda(m)q\to1$, $L_1(m)\to1$ and
$L_n(m)\to0$ for every $n\ge2$; consequently
\[
\Psi_m(z)\longrightarrow 1+z
\]
locally uniformly in $\D$, and $L_1(m)^{2}/16\to1/16$.
\end{proposition}

\begin{proof}
As $m\to0^{+}$, $K(m)\to\pi/2$ and $K(1-m)\to\infty$, so
$A=\pi K(1-m)/K(m)\to\infty$ and $q=e^{-A}\to0$. Dividing
\eqref{eq:normid} by $q$,
\[
\frac{1}{\Lambda q}=\sum_{k\ge0}\frac{q^{2k}}{(1+q^{2k+1})^{2}}
=\frac{1}{(1+q)^{2}}+O(q^{2})\longrightarrow 1 ,
\]
the tail being dominated by $\sum_{k\ge1}q^{2k}=q^{2}/(1-q^{2})$. Hence
$\Lambda q\to1$, and by \eqref{eq:Ln}
\[
L_n=(\Lambda q)\,\frac{nq^{n-1}}{1-q^{2n}}\longrightarrow
\begin{cases}1,&n=1,\\ 0,&n\ge2.\end{cases}
\]
Since $|L_n|\le2$ for all $n$, the family $\{\Psi_m\}$ is locally bounded in
$\D$, and coefficientwise convergence gives $\Psi_m\to1+z$ locally uniformly by
Vitali's theorem.
\end{proof}

Propositions~\ref{prop:limit0} and \ref{prop:limit} place the family between two
classical generators,
\begin{equation}\label{eq:interpolation}
1+z\ \xleftarrow[\ m\to0^{+}\ ]{}\ \Psi_m\ \xrightarrow[\ m\to1^{-}\ ]{}\
\frac{1+z}{1-z},
\end{equation}
the corresponding constants $L_1(m)^{2}/16$ running from $1/16$ to $1/4$. The
two endpoints are limits of the family and are not themselves members of it;
\eqref{eq:interpolation} is a structural interpolation statement, not a sharp
estimate for either limiting class.

\begin{table}[t]
\centering\footnotesize
\begin{tabular}{@{}ll@{}}
\toprule
Object & Expression\\
\midrule
Density & $\rho_m(\vartheta)=\cn^{2}(K(m)\vartheta/\pi\mid m)/C_{0}(m)$,
$\ C_{0}=[E-(1-m)K]/(mK)$\\
Generator & $\Psi_m(z)=\frac1{2\pi}\int_0^{2\pi}
\frac{e^{i\vartheta}+z}{e^{i\vartheta}-z}\rho_m(\vartheta)\,d\vartheta
=1+\sum_{n\ge1}L_nz^{n}$\\
Nome, scale & $Q=e^{-\pi K(1-m)/K(m)}$,
$\ \Lambda=2\pi^{2}/\{K[E-(1-m)K]\}$\\
Coefficients & $L_n=\Lambda\,nQ^{n}/(1-Q^{2n})$\\
Normalization & $\sum_{n\ge1}(-1)^{n-1}L_n=1$,
$\ \Lambda^{-1}=\sum_{k\ge0}q^{2k+1}(1+q^{2k+1})^{-2}$\\
Coupling & $L_2=\frac{2q\ell}{1+q^{2}}$,
$\ L_3=\frac{3q^{2}\ell}{1+q^{2}+q^{4}}$,
$\ L_4=\frac{4q^{3}\ell}{(1+q^{2})(1+q^{4})}$\\
Envelope & $\dfrac{4q}{1+q^{2}}<\ell\le\min\{\frac{1+q}{1-q},2\}$\\
Log-concavity & $L_2^{2}>L_1L_3$, $\ L_3^{2}>L_2L_4$ (strict)\\
\bottomrule
\end{tabular}
\caption{Principal identities and coefficient relations for $\Psi_m$
($q=Q(m)$, $\ell=L_1(m)$).}
\label{tab:identities}
\end{table}

\section{The derivative-subordination class $\Rm$}\label{sec:class}

\begin{definition}\label{def:class}
A \emph{Schwarz function} is an analytic $\omega:\D\to\D$ with $\omega(0)=0$. For
$0<m<1$,
\begin{equation}\label{eq:Rm}
\Rm=\Bigl\{f(z)=z+\sum_{n\ge2}a_nz^{n}\ \text{analytic in }\D:\
f'=\Psi_m\circ\omega\ \text{for some Schwarz function }\omega\Bigr\}.
\end{equation}
We write $f'\prec\Psi_m$ for this relation, the Schwarz-function formulation
\eqref{eq:Rm} being the definition.
\end{definition}

No univalence or starlikeness property of $\Psi_m$ is claimed or used; only
$\Ree\Psi_m>0$ enters.

\begin{proposition}\label{prop:univ}
Every $f\in\Rm$ is univalent in $\D$.
\end{proposition}

\begin{proof}
$\Psi_m\in\PP$ gives $\Ree f'(z)=\Ree\Psi_m(\omega(z))>0$ in $\D$; the
Noshiro--Warschawski criterion \cite{Noshiro1934} (see also
\cite[Thm.~2.16]{Duren1983} and \cite{MacGregor1962}) yields univalence.
\end{proof}

\begin{lemma}[Coefficient engine]\label{lem:engine}
Let $f\in\Rm$ with associated Schwarz function
$\omega(z)=u_1z+u_2z^{2}+u_3z^{3}+u_4z^{4}+\cdots$. Then
\begin{align}
a_2&=\frac{L_1u_1}{2},\label{eq:a2}\\
a_3&=\frac{L_1u_2+L_2u_1^{2}}{3},\label{eq:a3}\\
a_4&=\frac{L_1u_3+2L_2u_1u_2+L_3u_1^{3}}{4},\label{eq:a4}\\
a_5&=\frac{L_1u_4+L_2\bigl(2u_1u_3+u_2^{2}\bigr)+3L_3u_1^{2}u_2+L_4u_1^{4}}{5}
\label{eq:a5}.
\end{align}
\end{lemma}

\begin{proof}
Insert $\omega$ into $f'=\Psi_m\circ\omega=1+\sum_{k\ge1}L_k\omega^{k}$ and
compare with $f'=1+\sum_{n\ge2}na_nz^{n-1}$. Using
\[
\begin{aligned}
\omega^{2}&=u_1^{2}z^{2}+2u_1u_2z^{3}+(2u_1u_3+u_2^{2})z^{4}+\cdots,\\
\omega^{3}&=u_1^{3}z^{3}+3u_1^{2}u_2z^{4}+\cdots,\qquad
\omega^{4}=u_1^{4}z^{4}+\cdots,
\end{aligned}
\]
the coefficients of $z,z^{2},z^{3},z^{4}$ give
$2a_2=L_1u_1$, $3a_3=L_1u_2+L_2u_1^{2}$,
$4a_4=L_1u_3+2L_2u_1u_2+L_3u_1^{3}$ and
$5a_5=L_1u_4+L_2(2u_1u_3+u_2^{2})+3L_3u_1^{2}u_2+L_4u_1^{4}$.
\end{proof}

\section{Schur parametrization and the third Hankel determinant}
\label{sec:schur}

\subsection{Rotational normalization}

\begin{lemma}\label{lem:rotation}
$\Rm$ is invariant under $f\mapsto f_\tau$, $f_\tau(z)=e^{-i\tau}f(e^{i\tau}z)$,
and $|\Hd_3(1;f_\tau)|=|\Hd_3(1;f)|$. Consequently one may assume $u_1\ge0$.
\end{lemma}

\begin{proof}
$f_\tau'(z)=f'(e^{i\tau}z)=\Psi_m(\tilde\omega(z))$ with
$\tilde\omega(z)=\omega(e^{i\tau}z)$, a Schwarz function, so $f_\tau\in\Rm$ and
\[
\tilde u_n=u_ne^{in\tau},\qquad
a_n(f_\tau)=a_n(f)\,e^{i(n-1)\tau}.
\]
The five monomials of \eqref{eq:H3def} have weights
\[
a_3a_5:\ 2+4,\quad a_4^{2}:\ 3+3,\quad a_2^{2}a_5:\ 1+1+4,\quad
a_2a_3a_4:\ 1+2+3,\quad a_3^{3}:\ 2+2+2,
\]
all equal to $6$; hence $\Hd_3(1;f_\tau)=e^{6i\tau}\Hd_3(1;f)$. Taking $\tau$
with $u_1e^{i\tau}\ge0$ gives the last assertion.
\end{proof}

\subsection{The Schur algorithm}

Write $\omega(z)=z\phi(z)$ with $\phi:\D\to\overline{\D}$ analytic, and let
$\gamma_1=\phi(0)$. The Schur recursion \cite{Schur1917} produces
$\phi_0=\phi$, $\gamma_k=\phi_{k-1}(0)$ and
\begin{equation}\label{eq:schurrec}
\phi_{k-1}(z)=\frac{\gamma_k+z\phi_k(z)}{1+\overline{\gamma_k}\,z\phi_k(z)},
\qquad |\gamma_k|\le1 .
\end{equation}
Expanding \eqref{eq:schurrec} for $k=1,2,3$ with
$\phi_{k}=\gamma_{k+1}+O(z)$ and
\[
\frac{\gamma+W}{1+\bar\gamma W}
=\gamma+(1-|\gamma|^{2})\bigl(W-\bar\gamma W^{2}+\bar\gamma^{2}W^{3}\bigr)+O(W^{4})
\]
gives, after collecting powers of $z$,
\begin{align}
u_1&=\gamma_1,\qquad u_2=(1-|\gamma_1|^{2})\gamma_2,\qquad
u_3=(1-|\gamma_1|^{2})\bigl[(1-|\gamma_2|^{2})\gamma_3
-\overline{\gamma_1}\gamma_2^{2}\bigr],\notag\\
u_4&=(1-|\gamma_1|^{2})\Bigl\{\overline{\gamma_1}^{\,2}\gamma_2^{3}
+(1-|\gamma_2|^{2})\bigl[(1-|\gamma_3|^{2})\gamma_4\notag\\
&\qquad\qquad
-\overline{\gamma_2}\gamma_3^{2}
-2\overline{\gamma_1}\gamma_2\gamma_3\bigr]\Bigr\}.\label{eq:u4gamma}
\end{align}
After the normalization of Lemma~\ref{lem:rotation} we may write
\begin{equation}\label{eq:schurvars}
\gamma_1=x,\quad\gamma_2=ye_2,\quad\gamma_3=ue_3,\quad\gamma_4=ve_4,
\qquad x,y,u,v\in[0,1],\ |e_2|=|e_3|=|e_4|=1,
\end{equation}
and \eqref{eq:u4gamma} becomes
\begin{align}
u_1&=x,\qquad u_2=(1-x^{2})y\,e_2,\qquad
u_3=(1-x^{2})\bigl[(1-y^{2})u\,e_3-xy^{2}e_2^{2}\bigr],\notag\\
u_4&=(1-x^{2})\Bigl\{x^{2}y^{3}e_2^{3}
+(1-y^{2})\Bigl[(1-u^{2})v\,e_4-yu^{2}\frac{e_3^{2}}{e_2}
-2xyu\,e_2e_3\Bigr]\Bigr\}.\label{eq:schur}
\end{align}
The recursion \eqref{eq:schurrec} terminates when some $|\gamma_k|=1$, and the
extremal configuration of Section~\ref{sec:sym} is of exactly that type; the
following lemma fixes the resulting convention.

\begin{lemma}\label{lem:schurvalid}
Let $\omega$ be a Schwarz function and let $\gamma_1,\gamma_2,\dots$ be produced
by \eqref{eq:schurrec}. Then $|\gamma_k|\le1$ for every index at which
$\gamma_k$ is defined, and $\gamma_k$ fails to be defined only if
$|\gamma_j|=1$ for some $j<k$, in which case $\omega$ is a finite Blaschke
product of degree $j$. With the convention $\gamma_k:=0$ for every index beyond
the first $j$ with $|\gamma_j|=1$, the identities \eqref{eq:schur} hold for
every Schwarz function, with $x,y,u,v\in[0,1]$ and $|e_2|=|e_3|=|e_4|=1$.
\end{lemma}

\begin{proof}
The bound $|\gamma_k|\le1$ and the termination criterion are Schur's theorem
\cite{Schur1917}. If $|\gamma_1|=1$, then $\phi\equiv\gamma_1$, so $u_1=\gamma_1$
and $u_n=0$ for $n\ge2$; the right-hand sides of \eqref{eq:schur} reduce to
these values because each carries the factor $1-|\gamma_1|^{2}=0$. If
$|\gamma_2|=1$, then $\gamma_3$ and $\gamma_4$ enter $u_3$ and $u_4$ only
through the factor $1-|\gamma_2|^{2}=0$. If $|\gamma_3|=1$, then $\gamma_4$
enters $u_4$ only through $(1-|\gamma_3|^{2})\gamma_4=0$. In each case the value
assigned to the undefined parameters is immaterial.
\end{proof}

Only this direction enters the upper bound; equality is established in
Section~\ref{sec:sym} by an explicit Schwarz function.

\subsection{Phase grouping}

Substituting \eqref{eq:schur} into \eqref{eq:a2}--\eqref{eq:a5} and then into
\eqref{eq:H3def}, and dividing by $\ell^{2}$, produces a Laurent polynomial in
$e_2,e_3,e_4$. Two structural facts govern the whole proof.

\begin{proposition}\label{prop:grouping}
With $L_n=\ell\,r_n(q)$ as in Proposition~\ref{prop:coupling},
\begin{equation}\label{eq:P2P3}
\Hd_3(1)=\ell^{2}P_2+\ell^{3}P_3,
\end{equation}
where $P_2,P_3$ depend only on $q$ and on the Schur data. Consequently
$\Hd_3(1)/\ell^{2}$ is affine in $\ell$, and
\begin{equation}\label{eq:groups}
\frac{\Hd_3(1)}{\ell^{2}}
=\sum_{(i,j,k)\in\mathcal M}c_{ijk}(q,\ell,x,y,u,v)\,e_2^{i}e_3^{j}e_4^{k},
\end{equation}
where $\mathcal M$ consists of exactly twelve triples, and every $c_{ijk}$ is
a polynomial in $(x,y,u,v)$, affine in $\ell$ and affine in $v$, divided by a
factor of $R(q)=2160(1+q^{2})^{3}(1+q^{4})(1-q+q^{2})^{2}(1+q+q^{2})^{2}>0$.
\end{proposition}

\begin{proof}
Each of $a_2,\dots,a_5$ in \eqref{eq:a2}--\eqref{eq:a5} is, after substituting
$L_n=\ell r_n(q)$, equal to $\ell$ times an expression in $q$ and the $u_j$.
The five monomials in \eqref{eq:H3def} are therefore homogeneous in $\ell$ of
degree $2$ ($a_3a_5$, $a_4^{2}$) or $3$ ($a_2^{2}a_5$, $a_2a_3a_4$, $a_3^{3}$),
which is \eqref{eq:P2P3}. The remaining assertions are obtained by expanding
\eqref{eq:groups}; the structural dependence of the twelve coefficients is
recorded in Table~\ref{tab:structure} and their exact expressions in
Table~\ref{tab:groups} of \ref{app:groups}. The expansion is elementary
but lengthy; Part~A of the supplementary script reproduces it verbatim and
verifies $\#\mathcal M=12$, $\deg_\ell c_{ijk}\le1$ and $\deg_v c_{ijk}\le1$.
\end{proof}

Throughout we use the abbreviations
\begin{equation}\label{eq:XY}
X=1-x^{2}\in[0,1],\qquad Y=1-y^{2}\in[0,1] .
\end{equation}

\begin{table}[htbp]
\centering\small
\renewcommand{\arraystretch}{1.2}
\begin{tabular}{@{}ccccc@{}}
\toprule
Phase monomial & Label & $\ell$-dependence & $u$-structure & $v$-dependence\\
\midrule
$e_2^{-1}e_3^{2}$ & $C_{020}$ & affine in $\ell$ & $u^{2}$   & none\\
$1$               & $C_{100}$ & affine in $\ell$ & $1$       & none\\
$e_4$             & $E_{1}$   & affine in $\ell$ & $1-u^{2}$ & linear in $v$\\
$e_3$             & $C_{110}$ & affine in $\ell$ & $u$       & none\\
$e_3^{2}$         & $T_{1}$   & $\ell$-free      & $u^{2}$   & none\\
$e_2$             & $C_{200}$ & affine in $\ell$ & $1$       & none\\
$e_2e_4$          & $E_{2}$   & $\ell$-free      & $1-u^{2}$ & linear in $v$\\
$e_2e_3$          & $C_{21}$  & affine in $\ell$ & $u$       & none\\
$e_2^{2}$         & $C_{30}$  & affine in $\ell$ & $1$       & none\\
$e_2^{2}e_3$      & $T_{2}$   & $\ell$-free      & $u$       & none\\
$e_2^{3}$         & $C_{4}$   & affine in $\ell$ & $1$       & none\\
$e_2^{4}$         & $T_{3}$   & $\ell$-free      & $1$       & none\\
\bottomrule
\end{tabular}
\caption{Structure of the twelve grouped coefficients $c_{ijk}$ of
\eqref{eq:groups}. The $u$-column records the exact power of $u$, respectively
the factor $1-u^{2}$, carried by the coefficient; the remaining factor is
independent of $u$ and of $v$. Exact expressions: Table~\ref{tab:groups}.}
\label{tab:structure}
\end{table}

The twelve groups separate according to their dependence on $\ell$, $u$ and $v$
as shown in Table~\ref{tab:structure}. Seven of them,
\[
C_{4},\quad C_{30},\quad C_{21},\quad C_{200},\quad C_{110},\quad C_{100},
\quad C_{020},
\]
are $\ell$-affine and survive at $u=1$; these are the seven cores of
Section~\ref{sec:global}. The groups $T_{1},T_{2},T_{3}$ are $\ell$-free.
The remaining two, $E_{1}$ and $E_{2}$, are the only groups containing $e_4$;
each occurs as a factor independent of $u$ and $v$ times $v(1-u^{2})$, so both
vanish at $u=1$, and no other group contains $v$. The $u$-dependence of every
group is of degree $0$, $1$ or $2$.

Lemmas~\ref{lem:v} and \ref{lem:u} below use only this table. The exact
coefficients are recorded in \ref{app:groups}.

\begin{definition}[Phase-free majorant]\label{def:M3}
\begin{equation}\label{eq:M3}
M_3(q,\ell,x,y,u,v)=\sum_{(i,j,k)\in\mathcal M}\bigl|c_{ijk}\bigr| ,
\qquad\text{so that}\qquad
\frac{|\Hd_3(1)|}{\ell^{2}}\le M_3 .
\end{equation}
\end{definition}

The grouping in \eqref{eq:groups} must be performed \emph{before} taking moduli.
A term-by-term majorization of the expanded determinant is strictly coarser and
destroys the constant: for instance at $x=0$, $y=1$ the two surviving monomials
of $\Hd_3(1)/\ell^2$ carry the same phase $e_2^{3}$ and combine to
$\bigl|r_2/15-\ell/27\bigr|$, whereas separate moduli would give
$r_2/15+\ell/27$, which exceeds $1/16$ for $\ell$ near $2$.

\subsection{Reduction in $v$ and in $u$}

\begin{lemma}[Fourth Schur radius]\label{lem:v}
$M_3$ is affine and nondecreasing in $v$; hence
\[
\max_{0\le v\le1}M_3=M_3\big|_{v=1}.
\]
\end{lemma}

\begin{proof}
By Table~\ref{tab:structure}, $E_i=v(1-u^{2})k_i$ with $k_i$ independent of $u$
and $v$ $(i=1,2)$, and no other group contains $v$. Hence $|E_i|=v(1-u^{2})|k_i|$
and
\[
M_3=M_0+v(1-u^{2})\bigl(|k_1|+|k_2|\bigr),
\qquad \partial_v M_3=(1-u^{2})\bigl(|k_1|+|k_2|\bigr)\ge0,
\]
where $M_0=\sum_{g\ne E_1,E_2}|c_g|$ is independent of $v$.
\end{proof}

\begin{lemma}[Third Schur radius]\label{lem:u}
At $v=1$,
\begin{equation}\label{eq:ABC}
M_3(x,y,u)=A(x,y)+B(x,y)\,u+C(x,y)\,u^{2},
\end{equation}
where
\[
A=\bigl|C_{100}\bigr|+\bigl|C_{200}\bigr|+\bigl|C_{30}\bigr|+\bigl|C_4\bigr|
+\bigl|T_3\bigr|+|k_1|+|k_2|,\quad
B=\Bigl|\frac{C_{110}}{u}\Bigr|+\Bigl|\frac{C_{21}}{u}\Bigr|
+\Bigl|\frac{T_{2}}{u}\Bigr|,
\]
\[
C=\Bigl|\frac{C_{020}}{u^{2}}\Bigr|+\Bigl|\frac{T_{1}}{u^{2}}\Bigr|-|k_1|-|k_2|,
\qquad k_i=\frac{E_i}{v(1-u^{2})}\ \ (i=1,2),
\]
all displayed quotients being independent of $u$; in particular $B\ge0$. The
maximum over $u$ obeys
\begin{equation}\label{eq:umax}
\max_{0\le u\le1}M_3\le\max\Bigl\{M_3\big|_{u=1},\ A+\tfrac B2\Bigr\}.
\end{equation}
\end{lemma}

\begin{proof}
The decomposition \eqref{eq:ABC} is read off from the $u$-structure in
Table~\ref{tab:structure}: the groups $C_{100}$, $C_{200}$, $C_{30}$, $C_{4}$, $T_3$ are
independent of $u$; $C_{110},C_{21},T_2$ are $u$ times a $u$-free factor;
$C_{020},T_1$ are $u^{2}$ times a $u$-free factor; and $E_1,E_2$ carry the
factor $(1-u^{2})$, contributing $|k_i|$ to $A$ and $-|k_i|$ to $C$. As a sum of
moduli, $B\ge0$.

For \eqref{eq:umax} distinguish three cases.

\emph{$C\ge0$.} $M_3$ is convex in $u$ and $M_3'(0)=B\ge0$, so
$\max_{[0,1]}M_3=M_3(1)$.

\emph{$C<0$, $B+2C\ge0$.} $M_3'(u)=B+2Cu\ge B+2C\ge0$ on $[0,1]$, so again
$\max_{[0,1]}M_3=M_3(1)$.

\emph{$C<0$, $B+2C<0$.} Then $B<2|C|$, so $u_*=-B/(2C)=B/(2|C|)\in[0,1)$, and
\[
M_3(u_*)=A-\frac{B^{2}}{4C}=A+\frac{B^{2}}{4|C|}
<A+\frac{B^{2}}{2B}=A+\frac B2
\qquad (B>0);
\]
if $B=0$ then $u_*=0$ and $M_3(u_*)=A=A+B/2$.
\end{proof}

Thus everything reduces to two families of finitely many inequalities on
$(q,\ell,x,y)$: the \emph{endpoint face} $u=v=1$ and the \emph{interior-$u$
majorant} $A+B/2$.

\section{The sharp global bound}\label{sec:global}

\subsection{Convex-envelope reduction in $\ell$}

\begin{proposition}\label{prop:convex}
For fixed $q\in(0,1)$ and fixed $(x,y,u,v)\in[0,1]^{4}$, the function
$\ell\mapsto M_3$ is convex, and therefore
\begin{equation}\label{eq:concave}
\ell\longmapsto \frac1{16}-M_3
\end{equation}
is concave on the admissible interval
$\bigl(4q/(1+q^{2}),\ \min\{(1+q)/(1-q),2\}\bigr]$ of
Corollary~\ref{cor:envelope}. Consequently $\eqref{eq:concave}\ge0$ on that
interval as soon as it holds at its two endpoints; that is, it suffices to
verify the estimate on the three branches
\begin{equation}\label{eq:branches}
\mathrm L:\ \ell=\frac{4q}{1+q^{2}},\ 0<q<1;\qquad
\mathrm U_1:\ \ell=\frac{1+q}{1-q},\ 0<q\le\tfrac13;\qquad
\mathrm U_2:\ \ell=2,\ \tfrac13\le q<1 .
\end{equation}
\end{proposition}

\begin{proof}
By Proposition~\ref{prop:grouping} each grouped coefficient has the form
$c_{ijk}=a_{ijk}\ell+b_{ijk}$ with $a_{ijk},b_{ijk}$ independent of $\ell$;
hence $M_3=\sum|a_{ijk}\ell+b_{ijk}|$ is a sum of convex functions of $\ell$.
The target $1/16$ is a constant, $\Hd_3(1)$ having already been divided by
$\ell^{2}$ once in \eqref{eq:groups}; hence
$D(\ell):=\tfrac1{16}-M_3(\ell)$ is concave. Write
\[
I(q)=\Bigl(\tfrac{4q}{1+q^{2}},\ \min\bigl\{\tfrac{1+q}{1-q},2\bigr\}\Bigr],
\qquad
\overline{I}(q)=\Bigl[\tfrac{4q}{1+q^{2}},\
\min\bigl\{\tfrac{1+q}{1-q},2\bigr\}\Bigr],
\]
the interval $I(q)$ of Corollary~\ref{cor:envelope} being half-open because
Lemma~\ref{lem:load} is strict. As a difference of a constant and a finite sum of moduli of affine functions of
$\ell$, $D$ is continuous on $\mathbb R$ and in particular extends continuously
to the compact interval $\overline{I}(q)$, on which a concave function attains
its minimum at an endpoint. Hence
\[
\inf_{\ell\in I(q)}\bigl(\tfrac1{16}-M_3(\ell)\bigr)
\ \ge\
\min_{\ell\in\partial\overline{I}(q)}\bigl(\tfrac1{16}-M_3(\ell)\bigr),
\]
and it suffices to verify the estimate at the two endpoints of
$\overline{I}(q)$, the upper one switching at $q=1/3$; these are the three
branches \eqref{eq:branches}. The left endpoint is attained by no $m\in(0,1)$,
so the branch $\mathrm L$ is a relaxation.
\end{proof}

The envelope region strictly contains the curve
$\{(Q(m),L_1(m)):0<m<1\}$, so Proposition~\ref{prop:convex} proves more than is
needed.

\subsection{Sign cases}

Write $N=12$ and let $s=(s_g)\in\{\pm1\}^{N}$. The elementary identity
\begin{equation}\label{eq:maxs}
\sum_{g}|c_g|=\max_{s\in\{\pm1\}^{N}}\sum_{g}s_gc_g ,
\end{equation}
gives
\begin{equation}\label{eq:Ds}
\frac1{16}-\sum_g|c_g|\ge0
\quad\Longleftrightarrow\quad
D_s:=\frac1{16}-\sum_g s_gc_g\ge0\ \ \text{for every }s\in\{\pm1\}^{N}.
\end{equation}
A group whose sign is established may be frozen at that sign, since the maximum
in \eqref{eq:maxs} is then attained there; every group whose sign is not
established is carried through both alternatives. Eight of the twelve groups are
signed analytically.

\begin{lemma}\label{lem:easysigns}
For every $q\in(0,1)$, every $\ell$ in the closed envelope
$4q/(1+q^{2})\le\ell\le\min\{(1+q)/(1-q),2\}$, which contains the three
branches \eqref{eq:branches}, and every
$(x,y,u,v)\in[0,1]^{4}$,
\[
C_{020},\ C_{21},\ E_{2},\ T_{3}\ \ge\ 0,
\qquad
C_{4},\ E_{1},\ T_{1},\ T_{2}\ \le\ 0 .
\]
\end{lemma}

\begin{proof}
$X,Y\in[0,1]$ and $x,y,u,v\in[0,1]$, so the signs of $T_1,T_2,T_3,E_2$ are read
off from Table~\ref{tab:groups}. For the other four it suffices to sign the
three brackets, and $\ell(1+q^{2})\ge4q$ on the closed envelope by
Lemma~\ref{lem:load}:
\[
3\ell(1+q^{2})-8q\ge12q-8q=4q>0,
\]
which signs $C_{020}\ (\ge0)$ and $E_1\ (\le0)$;
\[
\ell(1+q^{2})(x^{2}+5)-2q(x^{2}+7)\ge4q(x^{2}+5)-2q(x^{2}+7)=2q(x^{2}+3)>0,
\]
which signs $C_{21}\ (\ge0)$; and, for $x\in[0,1]$,
\[
\ell(1+q^{2})(2x^{4}+5x^{2}+20)-18q(x^{4}-x^{2}+4)
\ge q\bigl(-10x^{4}+38x^{2}+8\bigr)\ \ge\ 8q>0,
\]
since $t\mapsto-10t^{2}+38t$ is nonnegative on $[0,1]$; this signs
$C_{4}\ (\le0)$.
\end{proof}

Only $C_{30},C_{200},C_{110},C_{100}$ remain. On a branch on which one of them
is sign-definite, its sign is established by an exact Bernstein certificate of
the type \eqref{eq:bernimp} applied to $\pm c_g$ and recorded in the
Supplementary Material; the others are carried through both alternatives. This
yields the case counts $2,4,16$ of Table~\ref{tab:arch}.

\subsection{Local coercivity at the extremal point}\label{ssec:local}

At $x=y=0$, $u=v=1$ the only surviving group is $T_1$, with
$|T_1|=1/16$; the deficit $\tfrac1{16}-M_3$ therefore vanishes there. This is
the extremal configuration of Section~\ref{sec:sym}. On the endpoint face of
the branch $\mathrm U_1$ a neighbourhood of this point is treated by the
following local estimate; the remaining part of that face is covered by exact
certificates (Proposition~\ref{prop:global}).

\begin{lemma}[Local coercivity]\label{lem:local}
On $\mathrm U_1$ let $D_\pm$ denote the normalized deficit
$1-16M_3\big|_{u=v=1}$ with $C_{30}$ frozen at either sign. Then $D_\pm$ has no
term of total degree $<2$ in $(x,y)$, and both have the same quadratic part
\begin{equation}\label{eq:Q2}
Q_2=2x^{2}+B(q)\,xy+\frac{14}{15}y^{2},\qquad
B(q)=\frac{4\bigl(5-9q+19q^{2}+5q^{3}\bigr)}{15(q-1)(1+q^{2})} .
\end{equation}
For $0<q\le\tfrac13$,
\begin{equation}\label{eq:Bbounds}
-\frac85<B(q)<0,
\end{equation}
hence
\begin{equation}\label{eq:Q2lower}
Q_2\ \ge\ \frac65x^{2}+\frac2{15}y^{2},
\end{equation}
and with $x=\rho w$, $y=\rho(1-w)$, $w\in[0,1]$,
\begin{equation}\label{eq:325}
\frac65w^{2}+\frac2{15}(1-w)^{2}
=\frac3{25}+\frac43\Bigl(w-\frac1{10}\Bigr)^{2}\ \ge\ \frac3{25}.
\end{equation}
Consequently there is an exact rational constant $M_{\mathrm{loc}}$ with
$|D_\pm-Q_2|\le\rho^{3}M_{\mathrm{loc}}$ on $0\le\rho\le1$ and
$\rho_0M_{\mathrm{loc}}<3/25$ for
\begin{equation}\label{eq:rho0}
\rho_0=\frac1{960},
\end{equation}
so that $D_\pm\ge\rho^{2}\bigl(\tfrac3{25}-\rho M_{\mathrm{loc}}\bigr)>0$ on
$0<x+y\le\rho_0$.
\end{lemma}

\begin{proof}
The absence of terms of degree $<2$ and the identification of \eqref{eq:Q2} are
finite expansions of the coefficients of Table~\ref{tab:groups} with
$\ell=(1+q)/(1-q)$; they are reproduced in Part~D of the supplementary script.
In $D_\pm$ every group other than $C_{30}$ enters with a sign that is fixed on
the whole triangle $x+y\le1$, including $0<x+y\le\rho_0$: for
$C_{020},C_{21},T_3$ ($\ge0$) and $C_4,T_1,T_2$ ($\le0$) by
Lemma~\ref{lem:easysigns}, and for $C_{100},C_{200},C_{110}$ because, by
Table~\ref{tab:groups}, each is (at $u=1$) a nonnegative monomial in
$x,y,X,Y$ times a factor depending on $q$ alone, whose sign on $\mathrm U_1$
($C_{100},C_{200}\ge0$, $C_{110}\le0$) is fixed by an exact Bernstein
certificate. Hence $1-16M_3|_{u=v=1}=\min\{D_+,D_-\}$ on $x+y\le1$.
For \eqref{eq:Bbounds}: $5-9q+19q^{2}$ has negative discriminant
$81-380<0$, so $5-9q+19q^{2}+5q^{3}>0$ for $q>0$, while $q-1<0$; hence $B(q)<0$.
Next, $B(q)>-\tfrac85$ is equivalent, after multiplying by the negative quantity
$15(q-1)(1+q^{2})$, to
\[
4+12q-52q^{2}-44q^{3}>0 ,\qquad 0<q\le\tfrac13,
\]
whose Bernstein coefficients in the variable $t=3q\in[0,1]$ are
$\bigl(4,\tfrac{16}3,\tfrac{128}{27},\tfrac{16}{27}\bigr)$, all positive; the
inequality follows. Given $|B|\le\tfrac85$, the form
$\tfrac45x^{2}+Bxy+\tfrac45y^{2}$ has nonnegative discriminant complement
$\tfrac{64}{25}-B^{2}\ge0$ and is therefore nonnegative on $x,y\ge0$, which is
\eqref{eq:Q2lower}. Identity \eqref{eq:325} is immediate. Finally, writing
$D_\pm-Q_2=\sum_{|\alpha|\ge3}c_\alpha(q)x^{\alpha_1}y^{\alpha_2}$ and putting
$M_{\mathrm{loc}}=\sum_{|\alpha|\ge3}\sup_{0<q\le1/3}|c_\alpha(q)|$, each
supremum bounded by an exact Bernstein enclosure of numerator and denominator in
$t=3q$, one gets $|D_\pm-Q_2|\le\rho^{3}M_{\mathrm{loc}}$ for $\rho\le1$. The
resulting exact rational value satisfies $M_{\mathrm{loc}}<18$, whence
$\rho_0M_{\mathrm{loc}}<18/960<3/25$.
\end{proof}

\subsection{The certificate principle}

Each remaining case is a polynomial positivity statement of the shape
\begin{equation}\label{eq:PR}
D(q,x,y)=\frac{P(q,x,y)}{R(q)},\qquad R(q)>0,
\end{equation}
so that it suffices to prove $P\ge0$ on the relevant region. The regions are
parametrized by the unit cube through the polynomial maps (affine in $t$,
bilinear in $(s,w)$)
\begin{equation}\label{eq:maps}
\begin{aligned}
&\mathrm U_1:\ q=\tfrac t3;\qquad
\mathrm U_2:\ q=\tfrac13+\tfrac{2t}3;\qquad
\mathrm L:\ q=t;\\[2pt]
&\text{lower triangle }x+y\le1:\quad x=\rho w,\ y=\rho(1-w),\
\rho=\rho_0+(1-\rho_0)s;\\
&\text{upper triangle }x+y\ge1:\quad x=1-sw,\ y=1-s(1-w),
\end{aligned}
\end{equation}
with $(t,s,w)\in[0,1]^{3}$. Here $\rho_0=1/960$ only for the endpoint face
$u=v=1$ on $\mathrm U_1$ (the complement of the region treated in
Lemma~\ref{lem:local}), and $\rho_0=0$ in every other case, in particular for
the interior-$u$ majorant $A+B/2$ on $\mathrm U_1$, whose lower-triangle
certificates therefore cover the full triangle $0\le x+y\le1$. Each map is onto
its region (for $\rho_0=0$ the edge $s=0$ is mapped to the origin). Writing
the transformed numerator in the tensor-product Bernstein basis of multidegree
$\alpha$,
\begin{equation}\label{eq:bern}
P(t,s,w)=\sum_{\alpha}b_\alpha B_\alpha(t,s,w),\qquad
B_\alpha\ge0\ \text{on }[0,1]^{3},
\end{equation}
one has the implication
\begin{equation}\label{eq:bernimp}
b_\alpha\ge0\ \ \text{for all }\alpha\quad\Longrightarrow\quad P\ge0
\ \text{on }[0,1]^{3},
\end{equation}
because the Bernstein basis is nonnegative there (see \cite{Farouki2012} for the
basic theory). The coefficients $b_\alpha$ are rational functions of the input
data and are computed in exact rational arithmetic; no floating-point step
enters. In every case arising below, \eqref{eq:bernimp} applies at the initial
multidegree, with no subdivision.

We display one certificate in full. Take the branch $\mathrm U_1$, the endpoint
face $u=v=1$, the lower triangle, and the sign vector
\[
s:\quad C_{020},C_{100},C_{200},C_{21},T_3\ \mapsto\ +1,
\qquad C_{110},T_1,T_2,C_4\ \mapsto\ -1,
\qquad C_{30}\ \mapsto\ +1,
\]
the frozen entries being those of Lemma~\ref{lem:easysigns} and of the
branch data of Table~\ref{tab:arch}, and the last entry the first of the two
alternatives for $C_{30}$. Substituting
\[
q=\frac t3,\qquad \ell=\frac{1+q}{1-q}=\frac{3+t}{3-t},\qquad
x=\rho w,\qquad y=\rho(1-w),
\]
\[
\rho=\frac1{960}+\frac{959}{960}\,s,\qquad (t,s,w)\in[0,1]^{3},
\]
into $D_s$ of \eqref{eq:Ds} and clearing denominators gives
$D_s=P(t,s,w)/\widetilde R(t)$ with
\begin{equation}\label{eq:repden}
\begin{aligned}
\widetilde R(t)&=\kappa\,(3-t)\,(9+t^{2})^{3}(81+t^{4})
(9-3t+t^{2})^{2}(9+3t+t^{2})^{2},\\
\kappa&=4786794979138807529472\times10^{11},
\end{aligned}
\end{equation}
which is positive on $[0,1]$. The polynomial $P$ has total degree $39$, $2000$
monomials, and multidegree $(19,10,10)$ in $(t,s,w)$; its Bernstein expansion
\eqref{eq:bern} therefore has $20\cdot11\cdot11=2420$ coefficients, all
nonnegative, with
\begin{equation}\label{eq:repbern}
\begin{aligned}
b_{0,0,0}&=35\,191\,331\,671\,980\,570\,449\,119\,543\,296\times10^{6},\\
b_{19,10,10}&=40\,457\,617\,793\,672\,828\,412\,110\,045\,184\times10^{12},
\end{aligned}
\end{equation}
\begin{equation}\label{eq:repmin}
\min_{i,j,k}b_{ijk}
=727\,920\,252\,421\,519\,281\,439\,371\,743\,232\times10^{4}>0 .
\end{equation}
By \eqref{eq:bernimp}, $P\ge0$ on $[0,1]^{3}$, hence $D_s\ge0$ on the
corresponding region. The remaining certificates have the same form and their
coefficient arrays are listed in the Supplementary Material.

\begin{table}[t]
\centering
\footnotesize
\setlength{\tabcolsep}{3pt}
\begin{tabular}{@{}lccccccc@{}}
\toprule
Branch & range & changing groups & cases &
multideg. & cert. & depth & unres.\\
\midrule
$\mathrm U_1$ & $0<q\le\frac13$, $\ell=\frac{1+q}{1-q}$ &
$C_{30}$ & $2$ & $(19,10,10)$ & $2+2$ & $0$ & $0$\\
$\mathrm U_2$ & $\frac13\le q<1$, $\ell=2$ &
$C_{200},C_{100}$ & $4$ & $(18,10,10)$ & $4+4$ & $0$ & $0$\\
$\mathrm L$ & $0<q<1$, $\ell=\frac{4q}{1+q^{2}}$ &
$C_{30},C_{200},C_{110},C_{100}$ & $16$ & $(20,10,10)$ & $16+16$ & $0$ & $0$\\
\bottomrule
\end{tabular}
\caption{Global certificate architecture. Certificate counts are per face and
per triangle, "$+$" separating the lower and upper triangles; the two faces are
the endpoint face $u=v=1$ and the interior-$u$ majorant $A+B/2$. On
$\mathrm U_1$ the lower-triangle certificates use $\rho_0=1/960$ on the endpoint
face and $\rho_0=0$ on the interior-$u$ face. In total $88$
exact rational Bernstein certificates, each with all Bernstein coefficients
nonnegative. Detailed data are in the Supplementary Material.}
\label{tab:arch}
\end{table}

\begin{proposition}[Global majorant bound]\label{prop:global}
For all $0<q<1$, all $\ell$ in the envelope \eqref{eq:envelope} and all
$(x,y,u,v)\in[0,1]^{4}$,
\begin{equation}\label{eq:M3bound}
M_3\le\frac1{16}.
\end{equation}
\end{proposition}

\begin{proof}
By Lemma~\ref{lem:v},
\[
M_3\le M_3\big|_{v=1},
\]
and by Lemma~\ref{lem:u},
\[
M_3\big|_{v=1}\le\max\Bigl\{M_3\big|_{u=v=1},\ A+\tfrac B2\Bigr\}.
\]
Both quantities on the right depend only on $(q,\ell,x,y)$, and by
Proposition~\ref{prop:convex}, whose proof applies verbatim to $A+\tfrac B2$ (a
finite sum of moduli of functions affine in $\ell$), each is bounded by $1/16$
on the whole envelope as soon as it is bounded by $1/16$ on
\[
\mathrm L,\qquad \mathrm U_1,\qquad \mathrm U_2 .
\]
Fix a branch and one of the two faces. By \eqref{eq:Ds} the inequality is
equivalent to $D_s\ge0$ for every sign vector $s$; the groups signed by
Lemma~\ref{lem:easysigns} and the branch-constant groups fix all but the
sign-changing cores of Table~\ref{tab:arch}, leaving $2$, $4$ and $16$ cases on
$\mathrm U_1$, $\mathrm U_2$ and $\mathrm L$ respectively. Each case is
considered on the two triangles $x+y\le1$ and $x+y\ge1$, with
\[
\begin{aligned}
\mathrm U_1,\ u=v=1:&\quad
\underbrace{x=y=0}_{M_3=1/16}\ \cup\
\underbrace{0<x+y\le\rho_0}_{\text{Lemma~\ref{lem:local}}}\ \cup\
\underbrace{\rho_0\le x+y\le1}_{\eqref{eq:maps},\ \rho_0=1/960}\ \cup\
\underbrace{x+y\ge1}_{\eqref{eq:maps}},\\
\text{all other cases}:&\quad
\underbrace{0\le x+y\le1}_{\eqref{eq:maps},\ \rho_0=0}\ \cup\
\underbrace{x+y\ge1}_{\eqref{eq:maps}} ,
\end{aligned}
\]
the second line comprising both faces on $\mathrm U_2$ and $\mathrm L$ and the
interior-$u$ majorant on $\mathrm U_1$. At $x=y=0$ on the endpoint face only
$T_1$ survives and $M_3|_{u=v=1}=|T_1|=1/16$ (Section~\ref{ssec:local}); on the
region covered by Lemma~\ref{lem:local} one has $D_\pm>0$ directly. On
every remaining region the statement has the form \eqref{eq:PR}, and
\eqref{eq:bernimp} applies at the initial multidegree: this yields
$2\cdot2+4\cdot2+16\cdot2=44$ certificates for the endpoint face and $44$ for
the interior-$u$ face, hence $88$ in all, each with all Bernstein coefficients
nonnegative, no subdivision and no unresolved box. Therefore $D_s\ge0$ in every
case, and $M_3\le1/16$.
\end{proof}

\subsection{Main theorem}

\begin{theorem}\label{thm:main}
Let $0<m<1$ and let $\Psi_m$ be the Herglotz--Carath\'eodory generator induced by
the normalized spherical-pendulum nutation profile, as in
Definition~\ref{def:Psi}. If $f\in\Rm$, then
\begin{equation}\label{eq:main}
\bigl|\Hd_3(1;f)\bigr|\ \le\ \frac{L_1(m)^{2}}{16}.
\end{equation}
The constant $L_1(m)^{2}/16$ is best possible; equality is attained by the
family exhibited in Theorem~\ref{thm:extremal}.
\end{theorem}

\begin{proof}
Let $f\in\Rm$ with Schwarz function $\omega$, and let $(x,y,u,v)$ and
$e_2,e_3,e_4$ be its Schur data as in \eqref{eq:schurvars}, the normalization
$u_1=x\ge0$ being permitted by Lemma~\ref{lem:rotation}. By
Lemma~\ref{lem:engine} and Proposition~\ref{prop:grouping},
\[
\frac{|\Hd_3(1;f)|}{L_1(m)^{2}}
=\Bigl|\sum_{(i,j,k)\in\mathcal M}c_{ijk}\,e_2^{i}e_3^{j}e_4^{k}\Bigr|
\le\sum_{(i,j,k)\in\mathcal M}|c_{ijk}|=M_3 .
\]
By Lemma~\ref{lem:load} and Corollary~\ref{cor:envelope} the pair
$(q,\ell)=(Q(m),L_1(m))$ lies in the envelope \eqref{eq:envelope}, and
$L_2,L_3,L_4$ are given by Proposition~\ref{prop:coupling}. Hence
Proposition~\ref{prop:global} applies:
\[
\frac{|\Hd_3(1;f)|}{L_1(m)^{2}}\le M_3\le\frac1{16}. \qedhere
\]
\end{proof}

\begin{remark}\label{rem:consistency}
By Proposition~\ref{prop:limit}, letting $m\to1^{-}$ in \eqref{eq:main} returns
the sharp bounded-turning constant $1/4$ of \cite{KL2021}, the generator
$\Psi_m$ tending to $(1+z)/(1-z)$ and the extremal family of
Section~\ref{sec:sym} tending to the corresponding pure-cubic bounded-turning
extremal. Theorem~\ref{thm:main} is thus a one-parameter elliptic deformation of
that result, consistent with it at the endpoint of the family.
\end{remark}

\section{Three-fold symmetric extremals}\label{sec:sym}

\begin{theorem}\label{thm:extremal}
Let $0<m<1$, $\theta\in\mathbb R$, and set
\begin{equation}\label{eq:extremal}
\omega_\theta(z)=e^{i\theta}z^{3},\qquad
f_\theta(z)=\int_{0}^{z}\Psi_m\bigl(e^{i\theta}t^{3}\bigr)\,dt .
\end{equation}
Then $f_\theta\in\Rm$,
\begin{equation}\label{eq:lacunary}
f_\theta(z)=z+\sum_{n\ge1}\frac{L_n(m)e^{in\theta}}{3n+1}\,z^{3n+1},
\end{equation}
so that $a_2=a_3=a_5=0$ and $a_4=L_1(m)e^{i\theta}/4$, and
\begin{equation}\label{eq:H3ext}
\Hd_3(1;f_\theta)=-a_4^{2}=-\frac{L_1(m)^{2}e^{2i\theta}}{16},
\qquad
\bigl|\Hd_3(1;f_\theta)\bigr|=\frac{L_1(m)^{2}}{16}.
\end{equation}
In particular the constant in Theorem~\ref{thm:main} is attained, and
\eqref{eq:main} is sharp.
\end{theorem}

\begin{proof}
$\omega_\theta$ is a Schwarz function, since $\omega_\theta(0)=0$ and
$|\omega_\theta(z)|=|z|^{3}<1$; hence $f_\theta\in\Rm$ by
Definition~\ref{def:class}. From \eqref{eq:Lseries},
\[
f_\theta'(z)=\Psi_m(e^{i\theta}z^{3})=1+\sum_{n\ge1}L_n(m)e^{in\theta}z^{3n},
\]
and termwise integration gives \eqref{eq:lacunary}. Reading off coefficients,
$a_k=0$ unless $k\equiv1\pmod3$, so $a_2=a_3=a_5=0$, while
$a_4=L_1e^{i\theta}/4$. Substituting into \eqref{eq:H3def},
\[
\Hd_3(1;f_\theta)=a_3a_5-a_4^{2}-a_2^{2}a_5+2a_2a_3a_4-a_3^{3}=-a_4^{2},
\]
which is \eqref{eq:H3ext}.
\end{proof}

\begin{proposition}[Three-fold rotational symmetry]\label{prop:sym}
Let $\zeta=e^{2\pi i/3}$. For every $m\in(0,1)$ and $\theta\in\mathbb R$,
\begin{equation}\label{eq:sym}
f_\theta(\zeta z)=\zeta f_\theta(z),\qquad z\in\D .
\end{equation}
\end{proposition}

\begin{proof}
By \eqref{eq:lacunary}, $f_\theta(z)=z+\sum_{n\ge1}A_nz^{3n+1}$ with
$A_n=L_n(m)e^{in\theta}/(3n+1)$. Since $\zeta^{3}=1$,
$\zeta^{3n+1}=\zeta$ for every $n\ge0$, whence
\[
f_\theta(\zeta z)=\zeta z+\sum_{n\ge1}A_n\zeta^{3n+1}z^{3n+1}
=\zeta\Bigl(z+\sum_{n\ge1}A_nz^{3n+1}\Bigr)=\zeta f_\theta(z). \qedhere
\]
\end{proof}

Extremal Schwarz functions of pure-power type, and the vanishing pattern they
impose on the initial coefficients, occur in other sharp coefficient problems as
well; see \cite{AMRM2026} for pure-power extremals under an even-vanishing
subordination hypothesis. Here the symmetry \eqref{eq:sym} is a consequence of
the extremal Schwarz function being the pure cubic $e^{i\theta}z^{3}$: the composition
$\Psi_m\circ\omega_\theta$ is supported on exponents divisible by $3$, and
integration shifts the support to $3n+1$. No claim is made that members of
$\Rm$ other than the extremal family have this symmetry.

We do not assert uniqueness of the extremal family modulo rotation; that would
require a complete analysis of the equality set of the chain of inequalities in
Section~\ref{sec:global}, which we have not carried out.

\section{The bi-univalent compatibility obstruction}\label{sec:biuniv}

The extremal configuration of Theorem~\ref{thm:extremal} does not survive the
passage to the inverse function. Let $f=f_\theta$ with $\xi=e^{i\theta}$, so
that by \eqref{eq:lacunary}
\[
f(z)=z+\frac{L_1\xi}{4}z^{4}+\frac{L_2\xi^{2}}{7}z^{7}+O(z^{10}),
\]
and let $g$ denote the inverse of $f$ near the origin. Since
$g'(f(z))f'(z)=1$, the inverse-side Schwarz function $\sigma$, defined by
$g'=\Psi_m\circ\sigma$, satisfies
$\Psi_m(\sigma(w))=1-L_1\xi w^{3}+O(w^{6})$ and hence
$\sigma(w)=-\xi w^{3}+O(w^{6})$: the pure cubic $-\xi w^{3}$ is the only
possible leading term. The next order is obstructed.

\begin{proposition}\label{prop:residual}
With $f=f_\theta$ and $\xi=e^{i\theta}$,
\begin{equation}\label{eq:residual}
[z^{6}]\Bigl(f'(z)\,\Psi_m\bigl(-\xi f(z)^{3}\bigr)-1\Bigr)
=\frac{\xi^{2}}{4}\bigl(8L_2-7L_1^{2}\bigr),
\end{equation}
and for every $0<m<1$,
\begin{equation}\label{eq:obstruction}
8L_2-7L_1^{2}<0 .
\end{equation}
Consequently $\sigma(w)\ne-\xi w^{3}$: the pure-cubic equality configuration
cannot hold simultaneously on the forward and on the inverse side.
\end{proposition}

\begin{proof}
For \eqref{eq:residual}, expand
\[
f'(z)=1+L_1\xi z^{3}+L_2\xi^{2}z^{6}+O(z^{9}),\qquad
f(z)^{3}=z^{3}+\tfrac34L_1\xi z^{6}+O(z^{9}),
\]
so that
\[
\Psi_m\bigl(-\xi f^{3}\bigr)
=1-L_1\xi z^{3}+\Bigl(L_2-\tfrac34L_1^{2}\Bigr)\xi^{2}z^{6}+O(z^{9}).
\]
Multiplying, the $z^{3}$ terms cancel and the coefficient of $z^{6}$ equals
\[
\xi^{2}\Bigl[L_2-L_1^{2}+L_2-\tfrac34L_1^{2}\Bigr]
=\xi^{2}\Bigl[2L_2-\tfrac74L_1^{2}\Bigr]
=\frac{\xi^{2}}{4}\bigl(8L_2-7L_1^{2}\bigr).
\]
For \eqref{eq:obstruction}, insert $L_1=\Lambda q/(1-q^{2})$ and
$L_2=2\Lambda q^{2}/(1-q^{4})$:
\[
8L_2-7L_1^{2}
=\Lambda q^{2}\Bigl[\frac{16}{1-q^{4}}-\frac{7\Lambda}{(1-q^{2})^{2}}\Bigr]
=-\frac{\Lambda q^{2}\bigl[7\Lambda(1+q^{2})-16(1-q^{2})\bigr]}
{(1-q^{2})^{2}(1+q^{2})} .
\]
By Lemma~\ref{lem:load} we may write $\Lambda=4(1-q^{2})/(1+q^{2})+\varepsilon$
with $\varepsilon>0$, and then
\[
7\Lambda(1+q^{2})-16(1-q^{2})
=\bigl[28(1-q^{2})+7\varepsilon(1+q^{2})\bigr]-16(1-q^{2})
=12(1-q^{2})+7\varepsilon(1+q^{2})>0 .
\]
Since $\Lambda q^{2}\bigl[(1-q^{2})^{2}(1+q^{2})\bigr]^{-1}>0$,
\eqref{eq:obstruction} follows. Were $\sigma(w)=-\xi w^{3}$, we would have
\[
f'(z)\,\Psi_m\bigl(-\xi f(z)^{3}\bigr)=f'(z)\,g'(f(z))=1
\]
identically, contradicting \eqref{eq:residual} and \eqref{eq:obstruction}.
\end{proof}

Proposition~\ref{prop:residual} asserts exactly this and no more: the sharp
configuration of Theorem~\ref{thm:extremal} does not transfer unchanged to a
bi-univalent setting in which the same pure-cubic structure is required on both
sides. It does not assert that $g'$ fails to be subordinate to $\Psi_m$, and it
does not yield a sharp Hankel estimate for any bi-univalent class. Accordingly
Theorem~\ref{thm:main} is stated for $\Rm$ only.

\section{Concluding remarks}\label{sec:concl}

The generator $\Psi_m$ of \eqref{eq:Psi} is attached to the normalized nutation
profile \eqref{eq:sn2} rather than prescribed analytically, and the mechanical
normalization equips its coefficients with the elliptic-nome law \eqref{eq:Ln}
and the identity \eqref{eq:normid}. For the resulting family $\Rm$,
\[
|\Hd_3(1;f)|\le\frac{L_1(m)^{2}}{16},\qquad 0<m<1,
\]
with equality for $f_\theta(z)=\int_0^z\Psi_m(e^{i\theta}t^{3})\,dt$, a family
satisfying $f_\theta(\zeta z)=\zeta f_\theta(z)$ for $\zeta=e^{2\pi i/3}$. The
bound interpolates between the two endpoints \eqref{eq:interpolation}, running
from $1/16$ at $\Psi_m\to1+z$ to the bounded-turning constant $1/4$ at
$\Psi_m\to(1+z)/(1-z)$.

Three problems are left open. Uniqueness of the extremal family modulo rotation
requires a complete analysis of the equality set of Section~\ref{sec:global} and
is not established here. Whether other coefficient functionals of $\Rm$ --- the
second Hankel determinant of logarithmic coefficients, or the generalized
Zalcman functionals --- admit bounds sharp uniformly in $m$ is unknown. Finally,
the interpolation \eqref{eq:interpolation} suggests asking whether $L_1(m)$ is
monotone in $m$.

\subsection*{Supplementary material}
\sloppy

The exact certificates underlying Proposition~\ref{prop:global} and
Lemma~\ref{lem:local} are contained in a single self-contained script
(\texttt{supplementary\_verification\_FINAL.py}, requiring only
\textsc{SymPy} and \textsc{NumPy}), together with a verification report, a
certificate table (\texttt{CERTIFICATE\_SUMMARY.csv}) and an execution log. The
script regenerates the twelve phase groups of \ref{app:groups}, the
decomposition of Lemma~\ref{lem:u}, the sign structure of
Table~\ref{tab:arch}, all $88$ Bernstein certificates in exact rational
arithmetic, and the local data of Lemma~\ref{lem:local}. No proprietary
software is required to reproduce the supplementary verification package, and no
step of the proof uses floating-point arithmetic. In the arXiv version the
package is distributed as ancillary files (directory \texttt{anc/}), together
with the complete execution logs and an independent re-derivation of the twelve
phase groups and of all $88$ certificates in Wolfram Mathematica, which agrees
with the Python computation case by case.

\section*{Declaration of generative AI and AI-assisted technologies in the
manuscript preparation process}

During the preparation of this work, the authors used the generative AI
assistants ChatGPT (OpenAI), Claude (Anthropic) and Kimi (Moonshot AI) to assist
with language refinement, organization of the mathematical exposition,
development and auditing of the verification scripts, and consistency checking;
Claude Code (Anthropic) was used for the final reproducibility audit of the
supplementary package. No generative-AI system is part of the mathematical
verification itself. After using these tools, the authors reviewed and edited
the content as needed and take full responsibility for the content of the
article.

\section*{Computational tools}

The exact finite positivity certificates described in Section~\ref{sec:global}
were generated with Python (SymPy, NumPy) and independently recomputed with
Wolfram Mathematica, in exact rational arithmetic; selected algebraic identities
were additionally checked with Maple.
These are mathematical computation tools, not generative-AI systems; they
regenerate the certificates, and the mathematical argument is contained in the
paper.

\section*{Data availability}

The supplementary verification package accompanying this article (in the arXiv
version: the ancillary directory \texttt{anc/}) contains a self-contained
script, the complete certificate table, the execution logs and the independent
verification sources; no other data were used.

\appendix
\setcounter{table}{0}
\setcounter{figure}{0}

\section{Exact twelve-phase expansion of $\Hd_3(1)/\ell^{2}$}
\label{app:groups}

The exact coefficients of the twelve grouped phase monomials of
\eqref{eq:groups} are collected here for reproducibility. Their structural
dependence on $\ell$, $u$ and $v$ is summarized in Table~\ref{tab:structure} and
is the only feature required for the reductions in Lemmas~\ref{lem:v} and
\ref{lem:u}. Throughout, $X=1-x^{2}$ and $Y=1-y^{2}$ as in \eqref{eq:XY}, and
$R(q)$ is the positive denominator of Proposition~\ref{prop:grouping}. The same
expressions are regenerated by Part~A of the supplementary verification script.

\begin{table}[htbp]
\centering\footnotesize
\renewcommand{\arraystretch}{1.5}
\begin{tabular}{@{}cl@{}}
\toprule
$e_2^{i}e_3^{j}e_4^{k}$ & coefficient $c_{ijk}$ in $\Hd_3(1)/\ell^{2}$\\
\midrule
$e_3^{2}e_2^{-1}$ &
$\dfrac{u^{2}x^{2}y\,XY\,\bigl[3\ell(1+q^{2})-8q\bigr]}{60(1+q^{2})}$
\quad$=:\ C_{020}$\\
$1$ &
$\dfrac{q^{3}x^{6}\,\bigl[8\ell\,\Phi(q)-3q\,\Xi(q)\bigr]}{R(q)}$
\quad$=:\ C_{100}$\\
$e_4$ &
$-\dfrac{v\,x^{2}(1-u^{2})XY\bigl[3\ell(1+q^{2})-8q\bigr]}{60(1+q^{2})}$
\quad$=:\ E_{1}$\\
$e_3$ &
$-\dfrac{q\,u\,x^{3}XY\bigl[4\ell(1+q^{2})(1+q^{2}+q^{4})-q(19q^{4}-26q^{2}+19)\bigr]}
{120(1+q^{2})^{2}(1+q^{2}+q^{4})}$
\quad$=:\ C_{110}$\\
$e_3^{2}$ &
$-\dfrac{u^{2}X^{2}Y\,(15+y^{2})}{240}$
\quad$=:\ T_{1}$\\
$e_2$ &
$\dfrac{q^{2}x^{4}y\,X\,(q^{4}-8q^{2}+1)\bigl[2\ell(1+q^{4})-3q(1+q^{2})\bigr]}
{90(1+q^{2})^{2}(1+q^{4})(1+q^{2}+q^{4})}$
\quad$=:\ C_{200}$\\
$e_2e_4$ &
$\dfrac{v\,y\,(1-u^{2})X^{2}Y}{15}$
\quad$=:\ E_{2}$\\
$e_2e_3$ &
$\dfrac{u\,x\,y\,XY\bigl[\ell(1+q^{2})(x^{2}+5)-2q(x^{2}+7)\bigr]}{60(1+q^{2})}$
\quad$=:\ C_{21}$\\
$e_2^{2}$ &
$\dfrac{q\,x^{2}y^{2}X\,\bigl[\,\Theta(q,x)\,\bigr]}
{360(1+q^{2})^{2}(1+q^{2}+q^{4})}
\quad=:\ C_{30}$,\\[-2pt]
&\hfill$\Theta(q,x)=4\ell(1+q^{2})(1+q^{2}+q^{4})(2x^{2}+1)
-9qx^{2}(q^{4}+10q^{2}+1)-24q(2q^{4}-7q^{2}+2)$\\
$e_2^{2}e_3$ &
$-\dfrac{u\,x\,y^{2}X^{2}Y}{120}$
\quad$=:\ T_{2}$\\
$e_2^{3}$ &
$-\dfrac{y^{3}X\bigl[\ell(1+q^{2})(2x^{4}+5x^{2}+20)-18q(x^{4}-x^{2}+4)\bigr]}
{540(1+q^{2})}$
\quad$=:\ C_{4}$\\
$e_2^{4}$ &
$\dfrac{x^{2}y^{4}X^{2}}{240}$
\quad$=:\ T_{3}$\\
\bottomrule
\end{tabular}
\caption{The twelve phase groups of $\Hd_3(1)/\ell^{2}$, with
$X=1-x^{2}$, $Y=1-y^{2}$,
$R(q)=2160(1+q^{2})^{3}(1+q^{4})(1-q+q^{2})^{2}(1+q+q^{2})^{2}$,
$\Phi(q)=q^{12}+29q^{10}-77q^{8}-50q^{6}-77q^{4}+29q^{2}+1$ and
$\Xi(q)=21q^{10}+63q^{8}-300q^{6}-300q^{4}+63q^{2}+21$. The seven
$\ell$-affine groups are named $C_\bullet$, the three $\ell$-free ones $T_\bullet$
and the two $e_4$-groups $E_\bullet$.}
\label{tab:groups}
\end{table}

\fussy
\end{document}